\documentclass[a4paper,reqno,11pt]{amsart}
\usepackage{amssymb, amsfonts}
\usepackage{fancyhdr, mathrsfs, graphicx, epsfig, amsmath, amsthm}
\usepackage{float}
\usepackage{enumitem}
\usepackage{amscd}
\usepackage{tikz, multicol}
\usepackage{booktabs}
\usepackage[colorlinks,linkcolor=blue,anchorcolor=blue,citecolor=red]{hyperref}
\usetikzlibrary{arrows,decorations.pathmorphing}
\usetikzlibrary{chains}

\theoremstyle{plain}
 \newtheorem{theorem}{Theorem}[section]
 \newtheorem{proposition}[theorem]{Proposition}
 \newtheorem{lemma}[theorem]{Lemma}
 \newtheorem{corollary}[theorem]{Corollary}
 \newtheorem*{assertion*}{Assertion}
 
 \newtheorem{open problem}[theorem]{Open problem}
 \newtheorem{proposed project}[theorem]{Proposed project}
\theoremstyle{definition}
 
 \newtheorem{definition}[theorem]{Definition}
\theoremstyle{remark}
 \newtheorem{remark}[theorem]{Remark}
 \numberwithin{equation}{section}

\title{The MMP singularities of GIT versus Baily-Borel compactifications, II: locally symmetric varieties of type IV}
\author{Dali Shen}
\date{\today}
\address{Beijing Institute of Mathematical Sciences and Applications, No. 544 Hefangkou, Huairou District, Beijing 101408, China}
\email{shendali@bimsa.cn}

\begin{document}

\setcounter{page}{1}
\pagenumbering{arabic}

\maketitle

\begin{abstract}
We compare the logarithmic singularities of Baily-Borel compactifications and Looijenga compactifications of arithmetic 
arrangement complements in type IV domains. For an arithmetic quotient of dimension at least three, 
it is well-known that its Baily-Borel compactification, equipped with the full divisorial orbifold boundary, 
is log canonical with Kawamata log terminal interior. Assuming that the complement of the arrangement open set in its 
Looijenga compactification has codimension at least two, 
we show that every nonempty arrangement produces a non-log-canonical pair, although the pair remains Kawamata log terminal 
on the common open set. Whenever a period map identifies the arrangement compactification with a GIT quotient, 
the birational transformation from the GIT quotient to the Baily-Borel compactification turns a non-log-canonical 
GIT pair to a log canonical Baily-Borel pair. 
Applications include the plane sextic model of degree two K3 surfaces, the Shah-Sterk model of degree two 
numerically polarized Enriques surfaces, and the unigonal-hyperelliptic arrangement models of degree six and 
degree eight K3 surfaces.
\end{abstract}

\tableofcontents

\section{Introduction}\label{sec:introduction}

Moduli spaces often admit compactifications arising from geometric invariant theory and from period maps. 
The former describe limits of geometric objects through semistable orbits, while the latter place the moduli problem in an 
arithmetic quotient of a Hermitian symmetric domain. When a period map identifies a geometric moduli space with 
an arithmetic arrangement complement, these constructions lead to birationally related projective models. A natural 
question is how their singularities compare in the sense of the Minimal Model Program (MMP). 
In this paper we study this question for locally symmetric varieties of type IV, 
with the divisorial orbifold structure included in the boundary.

The Baily-Borel compactification is defined by the graded algebra of automorphic forms \cite{Baily-Borel}. 
For a type IV domain, an arithmetic hyperplane arrangement gives a second compactification of its complement. 
Looijenga constructs this model by passing to an arrangement-dependent semitoric modification, 
blowing up the arrangement, and performing the arrangement contraction \cite{Looijenga-2003b,Looijenga-2016}. 
Under suitable assumptions, a polarized period map identifies the resulting compactification with a GIT 
quotient. This description makes it possible to compare logarithmic singularities using the divisors 
appearing in the arrangement construction.

The present work continues the comparison for ball quotients in \cite{Shen-2025}. The type IV setting has 
an additional feature at infinity: the Baily-Borel boundary may contain modular curves as well as points, 
and the intermediate compactification is semitoric. The interior discrepancy calculation nevertheless admits 
a uniform expression. Its numerical difference from the ball case comes from the canonical automorphic weight, 
which is $n$ for a type IV domain of dimension $n$, rather than $n+1$.

Let $\mathbb{D}$ be a type IV domain of dimension $n\geq 3$, let $\Gamma$ be an arithmetic group preserving 
the chosen component, and put 
\[
X=\mathbb{D}/\Gamma.
\]
Write $X^{*}$ for its Baily-Borel compactification and $\mathscr{L}$ for the automorphic $\mathbb Q$-line bundle, 
together with its extension to $X^{*}$. We use the weight one normalization induced by the tautological bundle 
$\mathbb{L}=\mathscr{O}_{\mathbb{D}}(-1)$. 
Let $D_{i}\subset X$ be all the irreducible divisorial branch components of the quotient map, and let 
$m_{i}$ be their generic ramification orders for the effective action of $\Gamma$. Define 
\[
\Delta^{*}=\sum_{i}\left(1-\frac{1}{m_{i}}\right)D_{i}^{*},
\qquad
D_{i}^{*}=\overline{D_{i}}^{X^{*}},
\qquad
\Delta=\Delta^{*}|_X.
\]
This is the full orbifold boundary. It is independent of the arrangement chosen for the birational modification: 
a branch divisor must be included even when it is placed in the arrangement complement. Since $n\geq3$, 
the Baily-Borel boundary has codimension at least two and contributes no additional Weil divisor.

Our starting point is the logarithmic canonical bundle formula on the Baily-Borel side, together with its 
consequence for singularities. It is not difficult to see that the divisor $K_{X^{*}}+\Delta^{*}$ is 
$\mathbb{Q}$-Cartier and 
\[
K_{X^{*}}+\Delta^{*}\sim_{\mathbb{Q}}n\mathscr{L}.
\]
Then we know that the pair $(X^{*},\Delta^{*})$ is log canonical (lc), and $(X,\Delta)$ is 
Kawamata log terminal (klt) from Alexeev's work \cite{Alexeev}, based on earlier work of Mumford \cite{Mumford}.

Now let $\mathscr{H}$ be an arithmetic type IV arrangement, let $X^{\circ}$ be its complement in $X$, 
and let $\widehat{X^{\circ}}$ be the associated compactification determined by the arrangement. 
The arrangement construction gives a common birational model
\[
\widehat{X^{\circ}}\xleftarrow{\ g\ }\widetilde{X}\xrightarrow{\ f\ }X^{*}.
\]
Let $\widehat{\mathscr{A}}$ denote the ample arrangement $\mathbb{Q}$-line bundle, normalized by the natural identification 
\[
\widehat{\mathscr{A}}|_{X^{\circ}}\simeq_{\mathbb{Q}}\mathscr{L}|_{X^{\circ}}.
\]
For the comparison we assume
\begin{equation}\label{eqn:intro-small-boundary}
\mathrm{codim}_{\widehat{X^{\circ}}}\big(\widehat{X^{\circ}}\setminus X^{\circ}\big)\geq2.
\end{equation}
Let $\widehat{\Delta}$ be the closure of $\Delta|_{X^{\circ}}$ in $\widehat{X^{\circ}}$, with its original coefficients. 
Thus it includes precisely the branch components that survive on the common open set.

For a proper arrangement intersection $\mathbb{P}(L)$ meeting $\mathbb{D}$, put 
\[
r_{L}=\mathrm{codim}_{\mathbb{D}}\mathbb{D}_{L},
\]
where $\mathbb{D}_{L}:=\mathbb{P}(L)\cap\mathbb{D}$. 
Denote by $E_{L}$ the corresponding arrangement divisor on $\widetilde{X}$, when $r_{L}=1$, this is the strict transform of 
the hyperplane divisor. Let $e_{L}$ be the ramification order of this divisorial valuation on a local uniformizing cover. 
It is the generic inertia order of the valuation, and need not equal to the order of the stabilizer of the
intersection. Our main result is the following.

\begin{theorem}[Theorem $\ref{thm:GIT-canonical-class}$ and $\ref{thm:GIT-non-log-canonicity}$]\label{thm:intro-GIT-pair}
Assume $\mathrm{codim}_{\widehat{X^{\circ}}}\big(\widehat{X^{\circ}}\setminus X^{\circ}\big)\geq2$. Then 
$K_{\widehat{X^{\circ}}}+\widehat{\Delta}$ is $\mathbb{Q}$-Cartier and 
\[
K_{\widehat{X^{\circ}}}+\widehat{\Delta}\sim_{\mathbb{Q}}n\widehat{\mathscr{A}}.
\]
For every proper interior arrangement intersection $L$, one has 
\[
a\big(E_{L},\widehat{X^{\circ}},\widehat{\Delta}\big)=-1-\frac{n-r_{L}}{e_{L}},
\qquad
\dim g(E_{L})=r_{L}-1.
\]
In particular, $r_{L}\leq n-1$, and the discrepancy is strictly	less than $-1$. If $\mathscr{H}$ is nonempty, the pair 
$(\widehat{X^{\circ}},\widehat{\Delta})$ is not lc, although its restriction to $X^{\circ}$ is klt.
\end{theorem}

The formula separates two local contributions. Choose compatible divisor representatives $P$ and $Q$ of $\mathscr{L}$ and 
$\widehat{\mathscr{A}}$, agreeing on $X^{\circ}$, and put $\Theta=g^{*}Q-f^{*}P$. The ordinary arrangement blowup and 
the ramification formula give 
\[
\mathrm{coeff}_{E_{L}}\Theta=\frac{1}{e_{L}},
\qquad
a(E_{L},X^{*},\Delta^{*})=\frac{r_{L}}{e_{L}}-1.
\]
Here the arrangement polarization permits a simple pole along each hyperplane on the uniformizing cover. 
This convention is essential at branch divisors. The codimension assumption extends the canonical relation from 
$X^{\circ}$ to the whole arrangement compactification, yielding the exact identity 
\[
g^{*}\big(K_{\widehat{X^{\circ}}}+\widehat{\Delta}\big)
=f^{*}(K_{X^{*}}+\Delta^{*})+n\Theta.
\]
Taking the coefficient of $E_{L}$ proves the discrepancy formula.

For an arrangement hyperplane $H$, the center $g(E_{H})$ is a point, and the formula specializes to 
\[
a\big(E_{H},\widehat{X^{\circ}},\widehat{\Delta}\big)
=-1-\frac{n-1}{m_{H}},
\]
where $m_{H}=1$ if the hyperplane is unramified. Thus every contracted arrangement hyperplane produces 
a non-lc point. Higher intersections give further centers of explicitly determined dimension, 
the argument does not exclude additional centers arising over the cusps.

Whenever the polarized period comparison identifies $\widehat{X^{\circ}}$ with a GIT compactification, 
the following corollary compares the corresponding GIT pair with the lc Baily-Borel pair. 
Both logarithmic canonical divisors are ample, but their discrepancies along the arrangement valuations differ 
by the polarization correction.
\begin{corollary}[Corollary $\ref{cor:non-lc to lc}$]
Assume the polarized period comparison identifies $\widehat{X^{\circ}}$ with a GIT compactification. 
If the relevant arrangement $\mathscr{H}$ is nonempty and 
$\mathrm{codim}_{\widehat{X^{\circ}}}\big(\widehat{X^{\circ}}\setminus X^{\circ}\big)\geq 2$, 
then the birational transformation $\widehat{X^{\circ}}\dashrightarrow X^{*}$ 
turns a non-lc pair $(\widehat{X^{\circ}},\widehat{\Delta})$ to the lc pair $(X^{*},\Delta^{*})$.
\end{corollary}
The conclusion concerns the specified pairs, rather than the underlying varieties 
with zero boundary. It is also conditional on ($\ref{eqn:intro-small-boundary}$): a divisorial complement can contribute
additional terms to the canonical relation, so the same formula cannot be inferred from the common open set alone.

We apply the comparison to K3 surfaces of degrees two, six, and eight, and to Enriques surfaces with 
a numerical polarization of degree two. 
For plane sextics, we use Shah's GIT model and Looijenga's period comparison \cite{Shah,Looijenga-2003b}. 
Our formula gives a non-lc pair with half the sextic discriminant as boundary: 
the unigonal valuation has discrepancy $-10$ and is centered at the triple conic point. 
For the Shah-Sterk Enriques model \cite{Looijenga-2003b,Fortuna}, our formula gives the special divisor
valuation discrepancy $-11/2$. In this case the common open set includes the generic Coble degeneration, 
whose branch component must remain in the surviving boundary \cite{Alexeev-Engel-Garza-Schaffler}.

For K3 surfaces of degrees six and eight, we obtain unconditional statements for the compactifications associated 
with the unigonal and hyperelliptic arrangements. Both mirror types have discrepancy $-10$, 
in degree six, a codimension-two hyperelliptic intersection also yields a curve center with discrepancy $-19/2$. 
These models preserve the trielliptic locus and must be distinguished from the customary complete-intersection 
GIT models studied by Li and Tian \cite{Li-Tian}. The applications therefore keep the arithmetic 
arrangement compactification and its possible GIT realization separate.

The paper is organized as follows. Section $\ref{sec:birational-operation}$ recalls the semitoric and 
arrangement constructions and the comparison with GIT. Section $\ref{sec:singularities}$ proves 
the Baily-Borel statements and computes the local coefficients along interior arrangement valuations. 
Section $\ref{sec:GIT-non-lc}$ establishes the canonical relation and discrepancy formula on the arrangement side. 
Section $\ref{sec:applications}$ treats the K3 and Enriques applications.

\medskip
\noindent\textbf{Declaration on the use of AI.} The author used ChatGPT to discuss proof strategy in this work.

\section{Birational operations in terms of arrangements}\label{sec:birational-operation}

In this section we briefly review the work on the birational relationships between the GIT compactification and Baily-Borel 
compactification in terms of an arrangement for the type IV domain quotients case. This was established in the seminal work 
of Looijenga \cite{Looijenga-2003b}. A more concise exposition on this topic came out later in \cite{Looijenga-2016}.

\subsection{Type IV arrangements}

Let $V$ be a complex vector space of dimension $n+2$ equipped with a nondegenerate bilinear form 
$\phi:V\times V\rightarrow \mathbb{C}$. Assume that $(V,\phi)$ is defined over $\mathbb{Q}$ in such a way that $\phi$ has 
signature $(2,n)$ relative to this $\mathbb{Q}$-structure. 

Denote by $V^{+}\subset V$ the set consisting of $z\in V$ with $\phi(z,z)=0$ and $\phi(z,\bar{z})>0$. Its projectivization 
$\mathbb{P}(V^{+})$ is therefore an open subset in the nonsingular quadric hypersurface in $\mathbb{P}(V)$ defined by 
$\phi(z,z)=0$. If we assign to $[z]\in\mathbb{P}(V^{+})$ the oriented plane $P_{[z]}$ spanned by the real part and 
the imaginary part of $z$ which is positive definite with respect to $\phi$, then we can identify $\mathbb{P}(V^{+})$ 
with the Grassmannian of positive definite real oriented $2$-planes in $V(\mathbb{R})$. This shows that $\mathbb{P}(V^{+})$ 
has two connected components that are exchanged by complex conjugation. The orthogonal group $\mathrm{O}(\phi)(\mathbb{R})$ 
acts transitively on $\mathbb{P}(V^{+})$ and the stabilizer of $[z]\in\mathbb{P}(V^{+})$ is 
$\mathrm{SO}(P_{[z]})\times\mathrm{O}(P_{[z]}^{\perp})$. Notice that its intersection with the identity component 
$\mathrm{O}(\phi)(\mathbb{R})^{\circ}$ of $\mathrm{O}(\phi)(\mathbb{R})$ is 
$\mathrm{SO}(P_{[z]})\times\mathrm{SO}(P_{[z]}^{\perp})$ and this is a maximal compact subgroup of 
$\mathrm{O}(\phi)(\mathbb{R})^{\circ}$. So each connected component of $\mathbb{P}(V^{+})$ is a Hermitian symmetric 
domain for $\mathrm{O}(\phi)(\mathbb{R})^{\circ}$. We choose one of the connected components once and for all, 
and denote it by $\mathbb{D}$. We denote by $\mathrm{O}(\phi)(\mathbb{R})^{+}$ the subgroup of 
$\mathrm{O}(\phi)(\mathbb{R})$ which leaves $V^{+}$ invariant.

Let $\mathbb{L}^{\times}$ be the corresponding component of $V-\{0\}$ so that the projection $\mathbb{L}^{\times}\rightarrow\mathbb{D}$ 
is a principal $\mathbb{C}^{\times}$-bundle. We may view this as the complement of the zero section of the tautological 
line bundle $\mathscr{O}_{\mathbb{P}(V)}(-1)$ restricted to $\mathbb{D}$ $\mathbb{L}:=\mathscr{O}_{\mathbb{D}}(-1)$, 
which can also be identified with: 
\[\mathbb{L}:=(\mathbb{L}^{\times}\times^{\mathbb{C}^{\times}}\mathbb{C})\rightarrow\mathbb{D}.\] 
We refer to this bundle as the \emph{natural automorphic line bundle} over $\mathbb{D}$. 
The group $\mathrm{O}(\phi)(\mathbb{R})^{+}$ acts on the line bundle $\mathbb{L}$ as well. 
A holomorphic function on $\mathbb{L}^{\times}$ which is homogeneous of degree $-m$ can be viewed as a holomorphic form 
on $\mathbb{D}$ of weight $m$, i.e., a holomorphic section of $\mathbb{L}^{\otimes m}$, and vice versa. 
Its $n$-th power $\mathbb{L}^{\otimes n}$ can be identified with the canonical bundle of $\mathbb{D}$ since 
there is a canonical isomorphism $\bigwedge^{n}T_{p}^{*}\mathbb{D}\cong\bigwedge^{n+2}V\otimes L^{\otimes n}$ if 
$p\in\mathbb{D}$ represents the line $L\subset V$ and $T_{p}^{*}\mathbb{D}$ denotes the cotangent space of $\mathbb{D}$ at $p$.

Every hyperplane $H\subset V$ defined over $\mathbb{Q}$ of signature $(2,n-1)$ gives rise to a nonempty hyperplane section 
$\mathbb{D}_{H}:=\mathbb{P}(H)\cap\mathbb{D}$ of $\mathbb{D}$. This is a Hermitian symmetric domain for its 
$\mathrm{O}(\phi)(\mathbb{R})^{+}$-stabilizer. It is a totally geodesic hypersurface of $\mathbb{D}$ and any such 
hypersurface is of this form. Notice that the normal bundle of $\mathbb{D}_{H}$ is naturally isomorphic to 
$\mathscr{O}_{\mathbb{D}_{H}}(1)\otimes_{\mathbb{C}}V/H$. Hence we have an equivariant isomorphism 
$(\mathscr{O}_{\mathbb{D}}(-1)\otimes\mathscr{O}_{\mathbb{D}}(\mathbb{D}_{H}))|_{\mathbb{D}_{H}}
\cong\mathscr{O}_{\mathbb{D}_{H}}\otimes_{\mathbb{C}}(V/H)$. We say that a collection $\mathscr{H}$ 
of totally geodesic hypersurfaces of $V$ is \emph{arithmetically defined} if $\mathscr{H}$, regarded as a subset of 
$\mathbb{P}(V^{*})$, is a finite union of orbits of an arithmetic subgroup of $\mathrm{O}(\phi)(\mathbb{Q})^{+}$ and 
has each point defined over $\mathbb{Q}$. Any collection thus obtained is locally finite on $\mathbb{D}$. We call 
such a collection $\mathscr{H}$ an \emph{(arithmetic) type IV arrangement}.

\begin{remark}
A complex ball naturally arises in a type IV domain. If $W$ is a complex vector space of dimension $n+1$ 
equipped with a Hermitian form $h:W\times W\rightarrow\mathbb{C}$ of signature $(1,n)$, then the complex ball 
$\mathbb{B}$ is the open subset in $\mathbb{P}(W)$ defined by 
$\mathbb{B}:=\{[z]\in\mathbb{P}(W)\mid h(z,z)>0\}$. Let $V:=W\oplus\overline{W}$ and it thus has signature $(2,2n)$. 
A real structure is given by regarding the exchange map as complex conjugation, and this yields a nondegenerate 
bilinear form $\phi$ defined over $\mathbb{R}$. If we choose an appropriate component $\mathbb{D}$, we thus 
get an embedding $\mathbb{B}\subset\mathbb{D}$. If $(W,h)$ is defined over an imaginary quadratic field, then 
$(V=W\oplus\overline{W},\phi)$ is defined over $\mathbb{Q}$ and an arithmetic arrangement on $\mathbb{D}$ restricts 
to one on $\mathbb{B}$.
\end{remark}

Let $\Gamma$ be an arithmetic subgroup of $\mathrm{O}(\phi)(\mathbb{R})^{+}$, that is, a subgroup of 
$\mathrm{O}(\phi)(\mathbb{R})^{+}$ which is commensurable with the 
$\mathrm{O}(\phi)(\mathbb{R})^{+}$-stabilizer of some lattice in $V(\mathbb{Q})$. 
It contains a subgroup of finite index $\Gamma'$ that is neat (meaning that the multiplicative subgroup of 
$\mathbb{C}^{\times}$ generated by the eigenvalues of its elements is torsion-free). Since $\Gamma'$ acts 
properly discontinuously on $\mathbb{D}$ and has no fixed points, the orbit space $\mathbb{D}/\Gamma'$ 
can be viewed as an analytic manifold. While we regard the $\Gamma$-quotient of $\mathbb{D}$, $\mathbb{D}/\Gamma$, 
as an orbifold and denote it by $X$. This orbifold structure records the isotropy groups of orbits. 
In particular, it detects the center of $\Gamma$ as the kernel of the action of $\Gamma$ on $\mathbb{D}$. 
On the other hand, the $\Gamma'$-quotient of $\mathbb{L}$ defines a line bundle over $\mathbb{D}/\Gamma'$. 
This drops to an orbifold line bundle, denoted by $\mathscr{L}$, over the orbifold $X$. A tensor power of 
$\mathscr{L}$ is by definition the $\Gamma$-quotient of the corresponding tensor power of $\mathbb{L}$.

\subsection{Semitoric compactification}

According to Baily-Borel \cite{Baily-Borel}, the orbit space $X=\mathbb{D}/\Gamma$ is a quasi-projective variety and it has 
a projective normal compactification defined by the Proj of the algebra of 
$\Gamma$-invariant automorphic forms on $\mathbb{D}$ 
\[
X^{*}:=\mathrm{Proj}\big(\bigoplus_{m\in\mathbb{Z}}H^{0}(\mathbb{D},\mathbb{L}^{\otimes m})^{\Gamma}\big)
\]
for which the graded algebra $\bigoplus_{m\in\mathbb{Z}}H^{0}(\mathbb{D},\mathbb{L}^{\otimes m})^{\Gamma}$ 
is finitely generated with generators in positive degree. We call this projective completion the 
\emph{Baily-Borel compactification} of $X$. The boundary of this compactification has dimension at most $1$ 
and usually is highly singular.

Assuming $\Gamma$ is neat, let $\mathscr{H}$ be a $\Gamma$-invariant collection of $\mathbb{Q}$-hyperplanes of $V$. 
For each $H\in\mathscr{H}$, the intersection $\mathbb{D}_{H}:=\mathbb{P}(H)\cap\mathbb{D}$ is a domain of the 
same type as $\mathbb{D}$ and its image in $X$ is thus of the same type as $X$. We denote this image by $X_{H}$. 
After replacing $\Gamma$ by a subgroup of finite index, we may assume that each hypersurface $X_{H}$ is 
without self-intersection in the following sense: the normalization map of its closure $\overline{X_{H}}^{X^{*}}$ 
is a homeomorphism and restricts to an isomorphism over $X_{H}$. The inclusion $X_{H}\hookrightarrow X$ extends to 
a finite morphism of Baily–Borel compactifications
\[
X_{H}^{*}\longrightarrow X^{*},
\]
which identifies $X_{H}^{*}$ with the normalization of $\overline{X_{H}}^{X^{*}}$. In particular, this morphism is 
injective and proper. Its image is a Weil divisor on $X^{*}$, but need not be Cartier. 
The purpose to introduce the semitoric compactification is to make the closures of the hypersurfaces $X_{H}$ in 
it support effective Cartier divisors that form an arrangement linearized by the 
automorphic line bundle $\mathscr{L}$ in the sense of \cite[Section 3]{Shen-2025}.

Let $W\subset V$ be an isotropic subspace defined over $\mathbb{R}$ (also called an $\mathbb{R}$-isotropic subspace), 
then it is of dimension at most $2$. Notice that $W\subset W^{\perp}$ while $\dim W+\dim W^{\perp}=\dim V$. The form 
$\phi$ naturally induces a symmetric bilinear form $\phi_{W}$ on $W^{\perp}/W$ defined by 
\[
\phi_{W}:(x+W,y+W)\mapsto \phi(x,y).
\]
The $0$-dimensional (resp. $1$-dimensional) boundary strata of $X^{*}$ correspond to $\Gamma$-orbits of 
$\mathbb{Q}$-isotropic lines (resp. $\mathbb{Q}$-isotropic planes).

Let $I$ be a $\mathbb{R}$-isotropic line in $V$. The induced form $\phi_{I}$ on $I^{\perp}/I$ has signature 
$(1,n-1)$. In order to embed $I^{\perp}/I$ in $\bigwedge^{2}V$ for the reason that will become clear later, 
it is better to consider $I\otimes I^{\perp}/I$ instead. Then we can still speak of its signature since $\phi$ induces 
the following symmetric bilinear map 
\[
(I\otimes I^{\perp}/I)(\mathbb{R})\times(I\otimes I^{\perp}/I)(\mathbb{R})\rightarrow I\otimes I
\]
which is still defined over $\mathbb{R}$ and the line $(I\otimes I)(\mathbb{R})$ has a natural orientation. 
This signature remains $(1,n-1)$ and the set of positive vectors is thus the union of an open convex cone and its 
antipode. The choice of the component $\mathbb{D}$ now singles out one of these two cones, and we denote this 
distinguished cone by $C_{I}$.

Let $J$ be an $\mathbb{R}$-isotropic plane in $V$. Then the induced form $\phi_{J}$ on $J^{\perp}/J$ has signature 
$(0,n-2)$. The punctured line $\bigwedge^{2}J(\mathbb{R})-\{0\}$ has two connected components which are open half-lines. 
The choice of the component $\mathbb{D}$ determines an orientation of $J(\mathbb{R})$ and thus singled out one of these 
two open half-lines. We denote this distinguished component by $C_{J}$.

It is clear that these cones, $C_{I}$'s and $C_{J}$'s, are mutually disjoint and that $C_{J}$ intersects the closure 
of $C_{I}$ if and only if $I\subset J$.

We also consider $\{0\}$ as an isotropic subspace of $V$ and we define $C_{0}$ to be $\{0\}$.

We call the disjoint union 
\[
C(\mathbb{D}):=\coprod_{\substack{W\subset V \\ W \, \mathbb{Q}-isotropic}}C_{W}
\]
the \emph{conical locus} of $\mathbb{D}$. For every $\mathbb{Q}$-isotropic line $I$, the explicit map 
$x\otimes(y+I)\mapsto x\wedge y$ gives an embedding $I\otimes I^{\perp}/I\hookrightarrow\bigwedge^{2}V$ so that we have 
$C_{I}\subset(I\otimes I^{\perp}/I)(\mathbb{R})\subset\bigwedge^{2}V(\mathbb{R})$. 
For every $\mathbb{Q}$-isotropic plane $J$, it is obvious that 
$C_{J}\subset\bigwedge^{2}J(\mathbb{R})\subset\bigwedge^{2}V(\mathbb{R})$. Since 
\[
\mathfrak{so}(\phi)=\{f\in\mathrm{End}(V)\mid\phi(f(x),y)=-\phi(x,f(y)) \; \text{for all} \; x,y\in V\},
\]
there is a natural identification $\bigwedge^{2}V=\mathfrak{so}(\phi)$ given by $x\wedge y\mapsto f_{x,y}$ 
such that $f_{x,y}(v)=\phi(x,v)y-\phi(y,v)x$. Therefore, the conical locus $C(\mathbb{D})$ is contained in 
$\mathfrak{so}(\phi)(\mathbb{R})$.

The semitoric compactification can be describe in terms of combinatorial data. It includes both the toroidal and the 
Baily-Borel compactifications as special cases.

Let $L$ be a finite dimensional complex vector space defined over $\mathbb{Q}$. A convex cone in $L(\mathbb{R})$ is 
said to be \emph{nondegenerate} if it contains no line, and \emph{rational} if it is spanned by a finite subset of 
$L(\mathbb{Q})$. A finite collection $\Sigma$ of nondegenerate rational convex cones in $L(\mathbb{R})$ is said to be a 
\emph{rational cone system} if every face of a member in $\Sigma$ also belongs to $\Sigma$ and the intersection of any two 
members in $\Sigma$ is a common face of both.

Let $C\subset L(\mathbb{R})$ be an open nondegenerate convex cone, and denote by $C_{+}\supset C$ the convex hull of 
$L(\mathbb{Q})\cap\overline{C}$. Then $C_{+}$ is again a nondegenerate convex cone. A subset of $C_{+}$ is said to be a 
\emph{locally rational cone in $C_{+}$} if its intersection with every rational subcone of $C_{+}$ is a rational cone. 
A collection of convex cones in $L(\mathbb{R})$ is called a \emph{locally rational decomposition of $C_{+}$} if their union 
equals $C_{+}$ and the restriction to every rational subcone of $C_{+}$ is a rational cone system.

Suppose $\sigma$ is a member of $\Sigma$. If $\tau\in\Sigma$ satisfies $\tau\geq\sigma$ and 
$\tau\cap C\neq\emptyset$, then it can be shown that the common zero set of the real linear forms on $L$ which 
are nonnegative on $\tau$ and vanish on $\sigma$ is a subspace that does not depend on the choice of $\tau$. 
We call this subspace the \emph{$\Sigma$-support space of $\sigma$} and denote it by $L_{\sigma}$. 
It is the complex linear span of $\sigma$ when it does not span an isotropic line $I$, otherwise $L_{\sigma}$ is the 
intersection of the hyperplane $I^{\perp}$ and the complex linear spans $\langle\tau\rangle_{\mathbb{C}}$ with 
$\tau\in\Sigma$ such that $\tau>\sigma$.

Let us return to the situation of the conical locus $C(\mathbb{D})$.

\begin{definition}\label{def:admissible-decomposition}
A $\Gamma$-invariant collection $\Sigma$ of convex cones in the faces of the conical locus of $\mathbb{D}$ is called an 
\emph{admissible decomposition of $C(\mathbb{D})$} if we have that (i) for every $\mathbb{Q}$-isotropic line $I$, the members 
of $\Sigma$ contained in $C_{I,+}$ define a locally rational decomposition of $C_{I,+}$, and (ii) there is also a compatibility 
condition: for every $\mathbb{Q}$-isotropic plane $J$ and any $\mathbb{Q}$-isotropic line $I\subset J$, the support space of 
$C_{J,+}$ in $I\otimes I^{\perp}/I$ relative to the decomposition $\Sigma|C_{I,+}$ (as defined above) has to be independent of 
the choice of $I$.

We need to specify for any $\sigma\in\Sigma$ its \emph{$\Sigma$-support space $V_{\sigma}\subset V$} accordingly: 
(1) if $\sigma$ lies in $C_{I,+}$ for some $\mathbb{Q}$-isotropic line $I$ but is not an isotropic half-line in $C_{I,+}$, 
then $V_{\sigma}$ is the subspace of $I^{\perp}$ containing $I$ corresponding to the complex linear span of $\sigma$; 
(2) if $\sigma=C_{J,+}$ for some $\mathbb{Q}$-isotropic plane, then $V_{\sigma}$ is the subspace of $J^{\perp}$ containing 
$J$ as given by condition (ii) above. (Since it depends also on $\Sigma$, we sometimes write $J_{\Sigma}$ for this space 
instead.)

The subspace $V_{\sigma}\cap V_{\sigma}^{\perp}$ of $V_{\sigma}$ is said to be the \emph{isotropic center $I(\sigma)$} of 
$\sigma$.
\end{definition}

We next see that an admissible decomposition $\Sigma$ of $C(\mathbb{D})$ gives rise to a so-called 
\emph{semitoric compactification} of $X=\mathbb{D}/\Gamma$.

Let $\pi_{\sigma}$ denote both the projection $V\rightarrow V/V_{\sigma}$ and its induced projectivization 
$\mathbb{P}(V)-\mathbb{P}(V_{\sigma})\rightarrow\mathbb{P}(V/V_{\sigma})$. Let $\Gamma_{\sigma}$ be the $\Gamma$-stabilizer of 
$\sigma$, and let $\Gamma^{\sigma}$ be the subgroup of $\Gamma_{\sigma}$ acting trivially on 
$V/V_{\sigma}$. Denote by $N_{I(\sigma)}$ the group of real orthogonal transformations of $V$ that act as the identity on 
$I(\sigma)$, $I(\sigma)^{\perp}/I(\sigma)$, and hence $V/I(\sigma)^{\perp}$. Moreover, denote by $N_{\sigma}$ the group of real 
orthogonal transformations of $V$ that fix $\sigma$ pointwise and act as the identity on both 
$V_{\sigma}/\langle\sigma\rangle_{\mathbb{C}}$ and $V/V_{\sigma}$.

Thus $N_{\sigma}$ is a subgroup of $N_{I(\sigma)}$. For our situation, if $I=I(\sigma)$ is a line, then $N_{\sigma}$ is the 
subgroup of $N_{I}$ given as the image of $(I\otimes V_{\sigma}/I)(\mathbb{R})$ under the exponential map; if $I$ is a plane, 
then $N_{\sigma}$ is a Heisenberg subgroup of $N_{I}$ whose quotient by its center is the image of 
$(I\otimes V_{\sigma}/I)(\mathbb{R})$ under the exponential map. Finally, we have $N_{\{0\}}=\{1\}$.
Notice that $N_{\sigma}\exp(\sqrt{-1}\sigma)$ is a semisubgroup of $\mathrm{O}(\phi)$ which preserves each fiber of the 
projection $\mathbb{D}\rightarrow\pi_{\sigma}\mathbb{D}$.

We form the disjoint union
\[
\mathbb{D}^{\Sigma}:=\coprod_{\sigma\in\Sigma}\pi_{\sigma}\mathbb{D}
\]
and equip it with a topology as follows. Given a subset $U\subset\mathbb{D}$ and $\sigma\in\Sigma$, we define the 
\emph{$(\Gamma,\sigma)$-saturation} of $U$ in $\mathbb{D}^{\Sigma}$ by 
\[
U^{\Sigma}(\Gamma,\sigma):=\coprod_{\tau\in\Sigma,\tau\leq\sigma}\pi_{\tau}\big(\Gamma^{\sigma}N_{\sigma}\exp(\sqrt{-1}\sigma)U\big).
\]
These saturated subsets form the basis of a topology on $\mathbb{D}^{\Sigma}$ as $U$ runs over the open subsets of $\mathbb{D}$ 
and $\sigma$ runs over $\Sigma$. The space $\mathbb{D}^{\Sigma}$ can be regarded as a ringed space as usual since it comes 
equipped with the sheaf of complex-valued, continuous, piecewise analytic functions. We can do the similar things for 
$(\mathbb{L}^{\times})^{\Sigma}:=\coprod_{\sigma\in\Sigma}\pi_{\sigma}\mathbb{L}^{\times}$. Notice that in either case, 
the group $\Gamma$ acts as a group of homeomorphisms. Put 
\[
X^{\Sigma}:=\mathbb{D}^{\Sigma}/\Gamma
\]
and regard it as a ringed space. 
The image of $\pi_{\sigma}\mathbb{D}$ under this projection is the orbit space of $\pi_{\sigma}\mathbb{D}$ by the group 
$\Gamma(\sigma):=\Gamma_{\sigma}/\Gamma^{\sigma}$, and we denote this orbit space by $X(\sigma)$. This is an algebraic 
torus when $\dim I(\sigma)=1$ and the total space of a bundle of abelian varieties over a modular curve when $\dim I(\sigma)=2$.

It can be shown that the ringed space $X^{\Sigma}$ is a normal analytic space. If $\Sigma'$ is another admissible decomposition 
of $C(\mathbb{D})$ which is refined by $\Sigma$, then we have a birational morphism of ringed spaces 
\[
X^{\Sigma}\rightarrow X^{\Sigma'}.
\]
In particular, when $\Sigma'$ is the coarsest admissible decomposition which recovers the Baily-Borel extensions $X^{*}$ as 
a normal analytic space, we have a morphism $X^{\Sigma}\rightarrow X^{*}$. Then the pullback of the automorphic 
$\mathbb{C}^{\times}$-bundle on $X^{*}$ to $X^{\Sigma}$ can be identified with $(\mathbb{L}^{\times}/\Gamma)^{\Sigma}$.

An arithmetic arrangement on $\mathbb{D}$ gives rise to an interesting example of such an admissible decomposition of 
$C(\mathbb{D})$, and hence a corresponding semitoric compactification as given above. Now let $\mathscr{H}$ be a collection of 
$\mathbb{Q}$-hyperplanes of $V$ of signature $(2,n-1)$, required to be a finite union of $\Gamma$-orbits. Then the corresponding 
collection of totally geodesic hypersurfaces $\mathscr{H}_{|\mathbb{D}}:=\{\mathbb{D}_{H}\}_{H\in\mathscr{H}}$ is locally 
finite on $\mathbb{D}$. For a $\mathbb{Q}$-isotropic line $I$, the $H\in\mathscr{H}$ containing $I$ correspond to 
$\mathbb{Q}$-hyperplanes in $I\otimes I^{\perp}/I$ of signature $(1,n-2)$, and these decompose $C_{I,+}$ into locally 
rational cones. For a $\mathbb{Q}$-isotropic plane $J$, define the associated support space $J_{\mathscr{H}}$ to be 
$\bigcap_{H\supset J}(H\cap J^{\perp})$, which is clearly independent of the choice of $I$. So conditions 
(i) and (ii) of Definition $\ref{def:admissible-decomposition}$ are satisfied and an admissible decomposition of 
$C(\mathbb{D})$ is thus given. We denote this admissible partition by $\Sigma(\mathscr{H})$.

\subsection{Compactifications of arrangement complements}

Let be given a $\Gamma$-invariant arithmetic arrangement $\mathscr{H}$ in $V$ as above. We define the \emph{arrangement 
complement} as 
\[
\mathbb{D}^{\circ}:=\mathbb{D}-\bigcup_{H\in\mathscr{H}}\mathbb{D}_{H}
\]
and its orbit space as 
\[
X^{\circ}:=\mathbb{D}^{\circ}/\Gamma
\]
respectively. We describe a compactification of $X^{\circ}$ determined by the corresponding arrangement. 
We note as above that the arrangement $\mathscr{H}$ gives rise to an admissible partition $\Sigma(\mathscr{H})$ 
of the conical locus $C(\mathbb{D})$. Any $H\in\mathscr{H}$ defines a hypersurface $X_{H}$ in $X$ which depends only 
on its $\Gamma$-orbit in $\mathscr{H}$. This collection of hypersurfaces is of course finite by assumption. 
The closure $X_{H}^{*}$ of $X_{H}$ on $X^{*}$ is a Weil divisor in general, and we denote its strict transform 
in $X^{\Sigma(\mathscr{H})}$ by $X_{H}^{\Sigma(\mathscr{H})}$.

From now on we assume that each $X_{H}$ is not self-intersected in the sense that its normalization is a homeomorphism 
that is an isomorphism over $X_{H}$, which can always be realized by passing to a subgroup of $\Gamma$ of finite index.

Let $L\subset V$ be a linear subspace defined over $\mathbb{R}$. Then $\mathbb{P}(L)$ meets $\mathbb{D}$ if and only if 
$L(\mathbb{R})$ contains a two-dimensional subspace on which $\phi$ is positive definite. 
If that is the case, $\mathbb{D}_{L}:=\mathbb{D}\cap\mathbb{P}(L)$ is totally geodesic in $\mathbb{D}$ 
and is the bounded symmetric domain for its complex-analytic automorphism group. Moreover, if $L$ is defined over $\mathbb{Q}$, 
then the $\Gamma$-stabilizer acts on $L$ as an arithmetic group and the closure of $\mathbb{D}_{L}$ in $\mathbb{D}^{*}$ 
is just the Baily-Borel extension of $\mathbb{D}_{L}$, and hence we denote this closure by $\mathbb{D}_{L}^{*}$. 
Likewise, the closure of $\mathbb{D}_{L}$ in $\mathbb{D}^{\Sigma(\mathscr{H})}$ is the semitoric extension defined by the 
restriction of $\mathscr{H}$ to $L$, and hence we denote this closure by $\mathbb{D}_{L}^{\Sigma(\mathscr{H})}$.

Let $\Lambda(\mathscr{H}_{|\mathbb{D}})$ denote the collection of subspaces $\mathbb{P}(L)$ of $\mathbb{P}(V)$ for which 
$L$ is the intersection of members of $\mathscr{H}$ and $\mathbb{P}(L)$ intersects $\mathbb{D}$. For an $L$ such that 
$\mathbb{P}(L)\in\Lambda(\mathscr{H}_{|\mathbb{D}})$, the image $X_{L}$ of $\mathbb{D}_{L}$ in $X$ depends only on the 
$\Gamma$-orbit of $\mathbb{P}(L)$ in $\Lambda(\mathscr{H}_{|\mathbb{D}})$. Thus it is a connected component of intersections 
of members of the arrangement $\mathscr{H}_{|\mathbb{D}}/\Gamma$, and each such component occurs once and only once. 
The closure of $X_{L}$ in $X^{*}$ (resp. $X^{\Sigma(\mathscr{H})}$) is the image of $\mathbb{D}_{L}^{*}$ (resp. 
$\mathbb{D}_{L}^{\Sigma(\mathscr{H})}$), and hence is denoted by $X_{L}^{*}$ (resp. $X_{L}^{\Sigma(\mathscr{H})}$).

Then, the closure $X_{H}^{\Sigma(\mathscr{H})}$ of the hypersurface $X_{H}$ in $X^{\Sigma(\mathscr{H})}$ supports an 
effective Cartier divisor, and the collection of these Cartier divisors becomes an arrangement on $X^{\Sigma(\mathscr{H})}$ 
linearized by $\mathscr{L}$, as desired. In fact, it is the smallest normalized blowup such that it is true.

There is a straightforward way to find a birational modification $\tilde{X}\rightarrow X^{\Sigma(\mathscr{H})}$ such 
that the preimage of the arrangement is a simple normal crossing divisor, which is described in \cite{Shen-2025}. 
The modification $\tilde{X}$ is obtained by blowing up successively the connected components of intersections of members of 
the arrangement in the order of increasing dimension. We can 
also regard it as the $\Gamma$-orbit space of a similar construction on $\mathbb{D}^{\Sigma(\mathscr{H})}$, namely, 
$\tilde{\mathbb{D}}\rightarrow\mathbb{D}^{\Sigma(\mathscr{H})}$ is the successive blowup of the submanifolds 
$\mathbb{D}_{L}^{\Sigma(\mathscr{H})}$.

Every $L\in\Lambda(\mathscr{H}_{|\mathbb{D}})$ determines an exceptional hypersurface $E(L)\subset\tilde{\mathbb{D}}$. 
The linearization defines the projectively normal space of $L$ as $\mathbb{P}(V/L)$. The members of $\mathscr{H}_{|\mathbb{D}}$ 
which contain $L$ (resp. intersect $L$) define an arrangement on $\mathbb{P}(V/L)$ (resp. on $L$), and we denote its 
arrangement complement by $\mathbb{P}(V/L)^{\circ}$ (resp. $L^{\circ}$). The preimage $E(L)^{\circ}$ of this arrangement 
complement in $E(L)$ has a natural product decomposition $L^{\circ}\times\mathbb{P}(V/L)^{\circ}$, and so we have a 
projection $E(L)^{\circ}\rightarrow\mathbb{P}(V/L)^{\circ}=\pi_{L}\mathbb{D}^{\circ}$.

The hypersurfaces $E(L)$ determine a stratification of $\tilde{\mathbb{D}}$. The intersection $\cap_{i}E(L_{i})$ is 
nonempty if and only if these members make up a flag: $L_{\bullet}:=L_{0}\subset L_{1}\subset\cdots\subset L_{r}$. 
The corresponding intersection $E(L_{\bullet})=\cap_{i}E(L_{i})$ has an open-dense subset that we denote by 
$E(L_{\bullet})^{\circ}$. Now $\tilde{\mathbb{D}}$ is the disjoint union of the arrangement complement 
$(\mathbb{D}^{\Sigma(\mathscr{H})})^{\circ}$ and the collection $E(L_{\bullet})^{\circ}$, where $L_{\bullet}$ 
runs over the nonempty flags of $\Lambda(\mathscr{H}_{|\mathbb{D}})$. Then we have a quotient map 
$\tilde{\mathbb{D}}\rightarrow\widehat{\mathbb{D}^{\circ}}$ which consists of the identity map on 
$(\mathbb{D}^{\Sigma(\mathscr{H})})^{\circ}$ and the projections $E(L)^{\circ}\rightarrow\mathbb{P}(V/L)^{\circ}$, 
with the quotient set $\widehat{\mathbb{D}^{\circ}}$ being the disjoint union of $(\mathbb{D}^{\Sigma(\mathscr{H})})^{\circ}$ 
and the projective arrangement complements $\mathbb{P}(V/L)^{\circ}$, endowed with the quotient topology.

Next let us see what happens over a boundary component. A $\mathbb{Q}$-isotropic plane $J$ defines the stratum 
$\pi_{J^{\mathscr{H}}}\mathbb{D}$ of $\mathbb{D}^{\Sigma(\mathscr{H})}$, where we recall that 
$J^{\mathscr{H}}:=\bigcap_{H\supset J}(J^{\perp}\cap H)$. The collection $\mathscr{H}^{J}$ of $\mathscr{H}$ consisting of 
members of $\mathscr{H}$ that contain $J$ defines an arrangement on $\pi_{J^{\mathscr{H}}}\mathbb{D}$. This arrangement 
is also operated in the manner as we described above, namely, blown up and then blown down. The arrangement complement 
is clearly unaffected by this operation and so appears in $\widehat{\mathbb{D}^{\circ}}$, which is just 
$\pi_{J^{\mathscr{H}}}\mathbb{D}^{\circ}$. The total transform of the arrangement on $\pi_{J^{\mathscr{H}}}\mathbb{D}$ 
also falls into $\widehat{\mathbb{D}^{\circ}}$, since it maps to the union of the strata $\pi_{L}\mathbb{D}^{\circ}$.

When $I$ is a $\mathbb{Q}$-isotropic line, then the collection $\mathscr{H}^{I}$ of members of $\mathscr{H}$ containing $I$ 
define an arrangement on $\mathbb{D}\cong\pi_{I}\mathbb{D}$. The latter yields a semitoric compactification. A stratum of 
this semitoric compactification that does not come from an isotropic plane is defined by a $\sigma\in\Sigma$ which meets 
$C_{I}$. In this case, $\pi_{\sigma}\mathbb{D}=\pi_{V_{\sigma}}\mathbb{D}$, where 
$V_{\sigma}:=\bigcap_{H\supset I}(I^{\perp}\cap H)$. We thus have that 
\[
\widehat{\mathbb{D}^{\circ}}=\mathbb{D}^{\circ}\cup\coprod_{L\in\Lambda(\mathscr{H}_{|\mathbb{D}})}\pi_{L}\mathbb{D}^{\circ}
	\cup\coprod_{\sigma\in\Sigma(\mathscr{H})}\pi_{V_{\sigma}}\mathbb{D}^{\circ}.
\]
We note that there might exist repetitions in this disjoint union: this happens, for instance, if two distinct members of 
$\Sigma$ which meet $C_{I}$ have the same linear span. We also regard $\widehat{\mathbb{D}^{\circ}}$ as an extension of 
$\mathbb{D}^{\circ}$ since the latter is open and dense in the former. If we pass to the $\Gamma$-orbit space, then 
\[
\widehat{X^{\circ}}:=\widehat{\mathbb{D}^{\circ}}/\Gamma
\]
is a compactification of $X^{\circ}$ for which the difference $\widehat{X^{\circ}}-X^{\circ}$ is decomposed into finitely many 
strata. Each stratum has the structure of an arrangement complement, which can be of projective type, of relative abelian 
type (over a modular curve), or of toric type.

As in the ball quotient case \cite{Shen-2025}, the $k$th power of a fractional ideal $\mathscr{I}$ on a variety $Y$ (where 
$k\in\mathbb{Z}_{+}$), denoted by $\mathscr{I}^{(k)}$, is the image of $\mathscr{I}^{\otimes k}$ in the sheaf of rational 
functions on $Y$ and hence is itself a fractional ideal. We define 
\[
\mathscr{L}(\mathscr{H}):=\sum_{H\in\mathscr{H}/\Gamma}\mathscr{L}_{X^{\Sigma(\mathscr{H})}}(X_{H}^{\Sigma(\mathscr{H})}).
\]
Since the arrangement on $X^{\Sigma(\mathscr{H})}$ is linearized by $\mathscr{L}$, the coherent pullback of $\mathscr{L}(\mathscr{H})$ 
to $\tilde{X}$ is a semiample line bundle that defines the contraction $\tilde{X}\rightarrow\widehat{X^{\circ}}$.

Suppose that no $1$-dimensional intersection of members of the arithmetic arrangement $\mathscr{H}$ in $V$ is positive 
semidefinite. Then the algebra of $\Gamma$-invariant automorphic forms 
\[
\bigoplus_{m\in\mathbb{Z}}H^{0}\big(\mathbb{D}^{\circ},(\mathbb{L}^{\circ})^{\otimes m}\big)^{\Gamma}
\]
is finitely generated with positive degree generators, and its Proj is the modification $\widehat{X^{\circ}}$ of $X^{*}$.

We can apply the above fact to a number of concrete examples of moduli spaces which happen to have a type IV domain quotient 
structure. Let be given an integral normal projective variety $Y$ with an ample line bundle $\eta$ and a reductive group $G$ 
acting on the pair $(Y,\eta)$. 
We are thus given a $G$-invariant open-dense subset $U\subset Y$ consisting of $G$-stable orbits. Then $G$ acts on $U$ properly 
and we have the orbit space $U/G$ as a quasi-projective orbifold with meanwhile the restriction $\eta|U$ descending to an 
orbifold line bundle $(\eta|U)/G$ over $U/G$. Geometric invariant theory tells us that the algebra of $G$-invariants 
$\bigoplus_{m\geq 0}H^{0}(Y,\eta^{\otimes m})^{G}$ is finitely generated. We denote 
its Proj by $Y^{ss}/\!\!/G$ because a point of this Proj can be interpreted as a minimal $G$-orbit in the semistable locus 
$Y^{ss}\subset Y$.

\begin{theorem}[\cite{Looijenga-2003b}]\label{thm:GIT compactifications}
Suppose we are given an identification of $(U,\eta|U)/G$ with a pair coming from a type IV arrangement 
$(X^{\circ},\mathscr{L}|X^{\circ})$, such that (i) the boundary $Y^{ss}/\!\!/G-U/G$ is of codimension at least $2$ in $Y^{ss}/\!\!/G$, 
and (ii) any nonempty intersection of members of the arrangement $\mathscr{H}$ with $\mathbb{L}^{\times}$ has dimension at least $2$. 
Then, for every sufficiently divisible positive integer $N$, this identification gives rise to an isomorphism 
\[
\bigoplus_{m\geq 0}H^{0}(Y,\eta^{\otimes Nm})^{G}\cong 
\bigoplus_{m\geq 0}H^{0}(\mathbb{D}^{\circ},(\mathbb{L}^{\circ})^{\otimes Nm})^{\Gamma}
\]
for which the algebra of automorphic forms is finitely generated. Moreover, the isomorphism 
$U/G\cong X^{\circ}$ extends to an isomorphism $Y^{ss}/\!\!/G\cong\widehat{X^{\circ}}$ by taking their Proj's.
\end{theorem}

\begin{remark}
(i) The arrangement $\mathscr{H}$ relevant to $\mathbb{D}^{\circ}$ in the theorem may not be the full arrangement 
associated to $\Gamma$ which endows $X$ with the full orbifold structure.
	
(ii) The identification demanded by the theorem usually comes from a period map. If so, the (co)dimension conditions in the theorem 
are often satisfied.
\end{remark}

\section{Singularities for locally symmetric varieties of type IV}\label{sec:singularities}

In this section we discuss what kind of logarithmic singularities a locally symmetric varieties of type IV has in view of 
the minimal model program.

There are mainly two types of MMP singularities on a compactification of a locally symmetric variety of type IV, one comes from the 
inside of the variety, and the other one comes from the boundary of the variety.

Throughout this section we assume $n\geq 3$. Thus
\begin{equation}\label{eqn:BB-codimension}
\dim(X^{*}\setminus X)\leq 1,
\qquad \mathrm{codim}_{X^{*}}(X^{*}\setminus X)\geq 2.
\end{equation}
We use $X$ and $X^*$ for the underlying normal varieties when discussing divisors and singularities. 
The automorphic orbifold line bundle $\mathscr{L}$ and its Baily-Borel extension will be regarded as 
$\mathbb{Q}$-line bundles: a sufficiently divisible positive tensor power is an ample line bundle on $X^{*}$.

For the statements involving ramification, we return to the original arithmetic group $\Gamma$, which need not be neat. 
The constructions made under the neatness assumption in the preceding section can be performed on a normal neat subgroup 
of finite index and then descended. 
If $\Gamma$ itself is neat, the interior quotient is unramified and all the indices $e_{L}$ attached below to interior 
arrangement divisors are one.

\subsection{Log canonicity on the Baily-Borel side}

Let $D_{1},\ldots,D_{s}$ be all the irreducible components of the divisorial branch locus of $\mathbb{D}\to X$. 
Write $m_{i}$ for the generic ramification order along $D_{i}$, computed for the effective action 
\[
\Gamma_{\mathrm{eff}}=\Gamma/\ker(\Gamma\to\mathrm{Aut}(\mathbb{D})).
\]
Equivalently, at a general point of a lift of $D_{i}$, the quotient in the normal direction has the form $z\mapsto z^{m_{i}}$. 
Let $D_{i}^{*}:=\overline{D_{i}}^{X^{*}}$ denote the closure of $D_{i}$ in $X^{*}$. 
Put
\begin{equation}\label{eqn:BB-boundary}
\Delta^{*}:=\sum_{i=1}^{s}\big(1-\frac{1}{m_{i}}\big)D_{i}^{*},
\qquad \text{and} \qquad\Delta:=\Delta^{*}|_{X}.
\end{equation}
This sum is finite, which can also be seen from the branch locus of a finite neat cover. This is the full orbifold boundary, 
and its definition is independent of the chosen relevant arrangement $\mathscr{H}$.
In particular, branch components not removed in $X^{\circ}$ must still occur in $\Delta^{*}$. The ineffective kernel of 
the action contributes no coefficient. If $\Gamma$ is neat, then $\Delta^{*}=0$.
By ($\ref{eqn:BB-codimension}$), there is no divisorial cusp boundary to be included in ($\ref{eqn:BB-boundary}$).

Recall that $\mathbb{L}=\mathscr{O}_{\mathbb{D}}(-1)$. At a point of $\mathbb{D}$ represented by a line $\ell\subset V$, 
the canonical identification from the preceding section gives
\[
\bigwedge^{n} T_{[\ell]}^{*}\mathbb{D}\cong\bigwedge^{n+2}V\otimes\ell^{\otimes n}.
\]
Therefore,
\begin{equation}\label{eqn:BB-canonical-weight}
K_{\mathbb{D}}\cong\mathbb{L}^{\otimes n}\otimes\bigwedge^{n+2}V.
\end{equation}
The determinant character has order at most two for the group $\Gamma\subset\mathrm{O}(\phi)(\mathbb{R})^{+}$ used here, 
and disappears after taking a suitable tensor power. Thus the canonical automorphic weight in the type IV case is $n$.

We use the following discrepancy convention. If $h:Z\to X^{*}$ is a normal birational model and $E$ is a prime divisor 
on $Z$, then
\[
a(E,X^{*},\Delta^{*}):=\mathrm{coeff}_{E}\big(K_{Z}-h^{*}(K_{X^{*}}+\Delta^{*})\big),
\]
whenever $K_{X^{*}}+\Delta^{*}$ is $\mathbb{Q}$-Cartier. This convention also applies to divisors already on $X^{*}$: 
their discrepancy is the negative of their boundary coefficient.

\begin{theorem}\label{thm:BB-canonical-class}
The divisor $K_{X^{*}}+\Delta^{*}$ is $\mathbb{Q}$-Cartier and satisfies
\begin{equation}\label{eqn:BB-canonical-class}
K_{X^{*}}+\Delta^{*}\sim_{\mathbb{Q}}n\mathscr{L}.
\end{equation}
\end{theorem}

\begin{proof}
Choose a normal neat subgroup $\Gamma'\subset\Gamma$ of finite index. Set $X'=\mathbb{D}/\Gamma'$ and let 
\[
\pi:X'^{*}\longrightarrow X^{*},\qquad
\mathscr{L}':=\pi^{*}\mathscr{L}
\]
be the induced finite morphism of Baily-Borel compactifications and the pulled-back automorphic $\mathbb{Q}$-line bundle.
Choose a smooth projective toroidal compactification $\tau:T'\to X'^{*}$ with simple normal crossings boundary
$D'=T'\setminus X'$.

The canonical extension theorem for automorphic bundles identifies the extension of the canonical automorphic bundle with 
logarithmic	top differentials on $T'$ \cite{Ash-Mumford-Rapoport-Tai,Mumford}. 
Together with ($\ref{eqn:BB-canonical-weight}$), this gives, for	sufficiently divisible $N>0$, an algebraic isomorphism 
\begin{equation}\label{eqn:BB-toroidal-bundle}
\omega_{T'}(D')^{\otimes N}\cong\tau^{*}(\mathscr{L}'^{\otimes nN}).
\end{equation}
Here the extension of $\mathscr{L}'$ is the pullback of its	Baily-Borel extension (compare \cite[Theorem 6.7]{Looijenga-2003b}).

Choose a $\mathbb{Q}$-Cartier divisor $P$ representing $\mathscr{L}$ and put $P'=\pi^{*}P$. Choose canonical divisors 
compatibly with a rational top differential on $X^{*}$ and its pullbacks. After increasing $N$ if necessary, 
($\ref{eqn:BB-toroidal-bundle}$) yields a rational function $u\in\mathbb{C}(X')^{\times}$ such that 
\begin{equation}\label{eqn:BB-toroidal-rational}
K_{T'}+D'=n\tau^{*}P'+\frac{1}{N}\mathrm{div}_{T'}(u).
\end{equation}
Since $n\geq3$, the Baily-Borel boundary $X'^{*}\setminus X'$ has codimension at least two. Every component of $D'$ is 
therefore contracted by $\tau$. Pushing forward	($\ref{eqn:BB-toroidal-rational}$) gives
\begin{equation}\label{eqn:BB-neat-rational}
K_{X'^{*}}=nP'+\frac{1}{N}\mathrm{div}_{X'^{*}}(u).
\end{equation}
In particular, $K_{X'^{*}}$ is $\mathbb{Q}$-Cartier and	$K_{X'^{*}}\sim_{\mathbb{Q}}n\mathscr{L}'$.
	
We now descend this divisor relation to $X^{*}$. To avoid presupposing $\mathbb{Q}$-Cartierness downstairs, write 
$\pi^{\#}$ for pullback of Weil divisors under the finite map $\pi$, defined using ramification orders at prime	divisors. 
The ramification formula and ($\ref{eqn:BB-boundary}$) give
\begin{equation}\label{eqn:BB-finite-Weil}
K_{X'^{*}}=\pi^{\#}(K_{X^{*}}+\Delta^{*}).
\end{equation}
Indeed, over a divisorial branch component $D_{i}$, the ramification order is $m_{i}$ and the ramification coefficient is 
\[
m_{i}-1=m_{i}(1-\frac{1}{m_{i}}).
\]
All prime divisors of $X^{*}$ meet $X$, so no additional divisorial term occurs at the Baily-Borel boundary.

Let $d=\deg\pi$. Subtracting $nP'$ from	($\ref{eqn:BB-finite-Weil}$), using 
($\ref{eqn:BB-neat-rational}$), and pushing forward under $\pi$,	we obtain
\begin{equation}\label{eqn:BB-norm-descent}
d(K_{X^{*}}+\Delta^{*}-nP)=\frac{1}{N}\mathrm{div}_{X^{*}}
(\mathrm{Nm}_{\mathbb{C}(X')/\mathbb{C}(X)}u).
\end{equation}
Here we have used $\pi_{*}\pi^{\#}=d$ on Weil divisors and the identity expressing the pushforward of a principal 
divisor as the divisor of the norm.

The right hand side of ($\ref{eqn:BB-norm-descent}$) is a principal $\mathbb{Q}$-divisor. Since $P$ is 
$\mathbb{Q}$-Cartier, this proves that $K_{X^{*}}+\Delta^{*}$ is $\mathbb{Q}$-Cartier and establishes 
($\ref{eqn:BB-canonical-class}$). Therefore, ($\ref{eqn:BB-finite-Weil}$) can now be written as the usual 
crepant pullback identity
\begin{equation}\label{eqn:BB-finite-crepant}
K_{X'^{*}}=\pi^{*}(K_{X^{*}}+\Delta^{*}).
\end{equation}
\end{proof}

Although the log canonicity on the Baily-Borel side is already known by Alexeev \cite{Alexeev}, based on earlier work 
of Mumford \cite{Mumford}, we still give a proof over here.

\begin{theorem}\label{thm:BB-log-canonicity}
The pair $(X^{*},\Delta^{*})$ is lc, and its restriction $(X,\Delta)$ to the interior is klt.
\end{theorem}

\begin{proof}
Use the normal neat cover $\pi:X'^{*}\to X^{*}$ and the smooth toroidal compactification $\tau:T'\to X'^*$ with 
simple normal crossings	boundary $D'$ from the proof of	Theorem $\ref{thm:BB-canonical-class}$. Keep the compatible 
choices of canonical divisors made there.

By ($\ref{eqn:BB-neat-rational}$), the divisor $K_{X'^{*}}$ is $\mathbb{Q}$-Cartier. Pulling back that equality under 
$\tau$ gives
\[
\tau^{*}K_{X'^{*}}=n\tau^{*}P'+\frac{1}{N}\mathrm{div}_{T'}(u).
\]
Comparison with ($\ref{eqn:BB-toroidal-rational}$) yields the exact crepant identity
\begin{equation}\label{eqn:BB-toroidal-crepant}
K_{T'}+D'=\tau^{*}K_{X'^{*}}.
\end{equation}
The pair $(T',D')$ is log smooth with all boundary coefficients equal to one, hence log canonical.
By ($\ref{eqn:BB-toroidal-crepant}$), the pair $(X'^{*},0)$ is therefore log canonical. 
Moreover, $X'$ is smooth because $\Gamma'$ is neat, so $(X',0)$ is klt.

We descend these assertions using the finite crepant identity ($\ref{eqn:BB-finite-crepant}$). Let $E$ be any divisorial 
valuation over $X^{*}$, and let $E'$ be an extension of $E$ to $\mathbb{C}(X')$, with ramification order $e=e(E'/E)$. 
Choose a normal birational model carrying $E$ and normalize	its base change to $X'^{*}$. At the generic point of $E'$, 
the	ramification divisor of the resulting finite morphism has coefficient $e-1$. Comparing canonical divisors with 
($\ref{eqn:BB-finite-crepant}$) gives
\[
a(E',X'^{*},0)=ea(E,X^{*},\Delta^{*})+(e-1).
\]
Equivalently, 
\begin{equation}\label{eqn:BB-finite-discrepancy}
a(E',X'^{*},0)+1=e(E'/E)(a(E,X^{*},\Delta^{*})+1).
\end{equation}
Since $(X'^{*},0)$ is log canonical, the left hand side is nonnegative. As $e(E'/E)>0$, every 
$a(E,X^{*},\Delta^{*})\geq -1$. Thus $(X^{*},\Delta^{*})$ is log canonical.

Finally, if the center of $E$ meets $X$, its generic point lies in $X$, and the center of $E'$ lies generically in 
$X'$. Since $X'$ is smooth, we have	$a(E',X'^{*},0)>-1$. Equation ($\ref{eqn:BB-finite-discrepancy}$) 
then gives $a(E,X^{*},\Delta^{*})>-1$. Hence $(X,\Delta)$ is klt.
\end{proof}

\begin{remark}\label{rem:BB-dimension}
The hypothesis $n\geq3$ is used to exclude divisorial Baily-Borel boundary. In dimension two, one-dimensional cusp strata 
are divisors, and their boundary must be incorporated into the logarithmic formula. No assumption on the codimension of 
$\widehat{X^{\circ}}\setminus X^{\circ}$ is needed for Theorem $\ref{thm:BB-log-canonicity}$ or for the local computations 
below.
\end{remark}

\subsection{Local valuations along interior strata}

Recall the birational morphisms constructed from $\mathscr{H}$:
\[
f:\tilde{X}\longrightarrow X^{\Sigma(\mathscr{H})}\longrightarrow X^{*},
\qquad
g:\tilde{X}\longrightarrow\widehat{X^{\circ}}.
\]
Let $\widehat{\mathscr{A}}$ denote the ample $\mathbb{Q}$-line bundle on $\widehat{X^{\circ}}$ whose pullback is the coherent 
pullback of the arrangement sheaf $\mathscr{L}(\mathscr{H})$. 
We use this weight-one normalization, together with the natural identification
\[
\widehat{\mathscr{A}}|_{X^{\circ}}\cong\mathscr{L}|_{X^{\circ}}.
\]
This is the polarization arising from Looijenga's arrangement contraction \cite[Section 7]{Looijenga-2003b}.

Choose rational sections of a common divisible power of these two $\mathbb{Q}$-line bundles which agree on $X^{\circ}$. 
Dividing their divisors by that power gives representatives $P$ on $X^{*}$ and $Q$ on $\widehat{X^{\circ}}$. Define
\begin{equation}\label{eqn:BB-Theta}
\Theta:=g^{*}Q-f^{*}P.
\end{equation}
This is a well-defined $\mathbb{Q}$-Cartier divisor on $\tilde{X}$: changing both compatible sections multiplies them by the same 
rational function and hence leaves their difference unchanged. It is supported on $\tilde{X}\setminus X^{\circ}$, and 
\begin{equation}\label{eqn:BB-Theta-bundles}
g^{*}\widehat{\mathscr{A}}\cong_{\mathbb{Q}}f^{*}\mathscr{L}\otimes\mathscr{O}_{\tilde{X}}(\Theta).
\end{equation}
We do not require $\Theta$ to be $g$-exceptional.

The pole convention in this definition is important when $\Gamma$ is not neat. On a small smooth uniformizing chart 
$W\subset\mathbb{D}$, choose a nonvanishing automorphic frame $\sigma$ and local equations 
$\ell_{H}$ of the hyperplanes meeting $W$. The arrangement sheaf is represented by the fractional sum
\begin{equation}\label{eqn:BB-fractional-sum}
\sigma\Big(\mathscr{O}_{W}+\sum_{\mathbb{D}_{H}\cap W\neq\varnothing}
\ell_{H}^{-1}\mathscr{O}_{W}\Big).
\end{equation}
The chart can be chosen so that this sum is finite. In the neat case, this agrees with the sheaf $\mathscr{L}(\mathscr{H})$ 
already defined. For general $\Gamma$, we use the same expression on a smooth uniformizing chart, allowing a simple pole 
along each arrangement hyperplane. If such a hyperplane lies over a branch divisor $D_{i}$ of ramification order $m_{i}$, 
then at a general point the quotient map has the form $s=t^{m_{i}}$ in the normal direction. 
Twisting by the reduced divisor $D_{i}$ downstairs would therefore allow a pole of order $m_{i}$ upstairs, 
since $s^{-1}$ pulls back to $t^{-m_{i}}$.

\begin{lemma}\label{lem:BB-descent}
Choose a normal neat subgroup $\Gamma'\subset\Gamma$ of finite index, sufficiently small that the arrangement hypersurfaces 
have no self-intersections, and put $F=\Gamma/\Gamma'$. Write 
\[
g':\tilde{X}'\longrightarrow Z',
\qquad
g:\tilde{X}\longrightarrow Z=\widehat{X^{\circ}}
\]
for the arrangement contractions at levels $\Gamma'$ and $\Gamma$, respectively. 
Let $\mathscr{M}'$ be the coherent pullback to $\tilde{X}'$ of the arrangement sheaf $\mathscr{L}'(\mathscr{H})$. 
If $p:\tilde{X}'\to\tilde{X}$ is the quotient map, then 
\[
p^{*}g^{*}\widehat{\mathscr{A}}\simeq_{\mathbb{Q}}\mathscr{M}',
\]
compatibly with the natural identification of both sides with the automorphic line bundle over the arrangement complement.
\end{lemma}

\begin{proof}
The group $F$ permutes the arrangement hypersurfaces and preserves the fractional sum defining $\mathscr{L}'(\mathscr{H})$. 
The arrangement modification is therefore $F$-equivariant, and $\mathscr{M}'$ carries its natural $F$-linearization. 
By Theorem 7.4 of \cite{Looijenga-2003b}, a sufficiently divisible power $(\mathscr{M}')^{\otimes k}$ defines $g'$. 
Thus there is an ample line bundle $B'$ on $Z'$ with an $F$-equivariant identification
\[
(g')^{*}B'\simeq(\mathscr{M}')^{\otimes k}.
\]
Here the linearization of $B'$ is the one induced by the action on sections. The quotient of $g'$ by $F$ is $g$: 
both levels are obtained from the same arrangement construction by taking the respective arithmetic quotients. 
In particular, $Z=Z'/F$.

Let $q: Z'\to Z$ be the quotient map and set $d=|F|$. Each point stabilizer acts trivially on the corresponding fiber 
of $(B')^{\otimes d}$, so this power descends to an ample line bundle $B$ on $Z$. Since $B$ has automorphic weight 
$kd$, the weight-one polarization of the quotient contraction is 
\[
\widehat{\mathscr{A}}=\frac{1}{kd}[B]\qquad\text{in }\mathrm{Pic}(Z)_{\mathbb{Q}}.
\]
The identity $g\circ p=q\circ g'$ now gives 
\[
p^{*}g^{*}B\simeq(g')^{*}q^{*}B\simeq(\mathscr{M}')^{\otimes kd}.
\]
Dividing by $kd$ proves the claim. Over the arrangement complement the fractional sum has no poles, 
so the identification there is the original automorphic one.
\end{proof}

Let $\mathbb{P}(L)\in\Lambda(\mathscr{H}_{|\mathbb{D}})$ be a proper arrangement intersection, and put
\[
r_{L}:=\mathrm{codim}_{V} L=\mathrm{codim}_{\mathbb{D}}\mathbb{D}_{L},
\qquad
\mathbb{D}_{L}^{\circ}:=\mathbb{D}_{L}\setminus\bigcup_{\substack{H\in\mathscr{H}\\L\not\subset H}}
(\mathbb{D}_{L}\cap\mathbb{D}_{H}).
\]
Write $E_{L}\subset\tilde{X}$ for the image of the divisor $E(L)\subset\tilde{\mathbb{D}}$ from the preceding construction. 
For $r_{L}=1$, $E_{L}$ denotes the strict transform of the corresponding hyperplane divisor.

Choose a local uniformizing cover, denoted by $\rho$, of the arrangement resolution near the generic point of $E_{L}$, 
and let $E'_{L}$ be a prime divisor above $E_{L}$. Define $e_{L}$ by
\begin{equation}\label{eqn:BB-valuation-order}
\rho^{\#}E_{L}=e_{L}E'_{L}\quad\text{at the generic point of }E'_{L}.
\end{equation}
Thus $e_{L}$ is the ramification order of the corresponding divisorial valuation. It is the order of the generic inertia group 
(which consists of the deck transformations that fix every point of the divisor), 
rather than the order of the whole stabilizer of $L$. For a deeper stratum it need not equal to the branch order of a chosen 
hyperplane containing $L$.

\begin{proposition}\label{prop:BB-local-coefficients}
With the notation above,
\begin{equation}\label{eqn:BB-local-coefficients}
\displaystyle
\mathrm{coeff}_{E_{L}}\Theta=\frac{1}{e_{L}},
\qquad
a(E_{L},X^{*},\Delta^{*})=\frac{r_{L}}{e_{L}}-1.
\end{equation}
In particular, $a(E_{L},X^{*},\Delta^{*})>-1$.
\end{proposition}

\begin{proof}
Put $r=r_{L}$ and take a general point of $\mathbb{D}_{L}^{\circ}$. The defining linear forms of the hyperplanes containing $L$ 
span the conormal space of $\mathbb{D}_{L}$ in $\mathbb{D}$. Indeed, $L^{\perp}$ is negative definite and has dimension $r$, 
so the intersection is transversal in precisely these $r$ normal directions. 
Choose $r$ independent defining forms and divide them by a common nonvanishing affine coordinate. They give normal coordinates 
$w_{1},\ldots,w_{r}$, which we complete by coordinates $x_{1},\ldots,x_{n-r}$ along $\mathbb{D}_{L}$. Every other hyperplane 
containing $L$ has an equation linear in the $w_{i}$.

Near the generic point of $E'_{L}$, the arrangement blowup has the ordinary blowup chart
\begin{equation}\label{eqn:BB-blowup-chart}
\Phi(x,t,y_{2},\ldots,y_{r})=(x,w_{1}=t,w_{2}=ty_{2},\ldots,w_{r}=ty_{r}),
\qquad E'_{L}=(t=0).
\end{equation}
Earlier blowups are isomorphisms near the generic point of $\mathbb{D}_{L}$, and the subsequent centers meet this exceptional 
divisor in proper subvarieties. They do not change its generic valuation. When $r=1$, ($\ref{eqn:BB-blowup-chart}$) is the 
identity chart and $E'_{L}$ is the original hyperplane divisor.

Wedge the differentials in ($\ref{eqn:BB-blowup-chart}$) to obtain
\begin{align*}
&\Phi^{*}(dx_{1}\wedge\cdots\wedge dx_{n-r}\wedge dw_{1}\wedge\cdots\wedge dw_{r})\\
&=t^{r-1}dx_{1}\wedge\cdots\wedge dx_{n-r}\wedge dt\wedge dy_{2}\wedge\cdots\wedge dy_{r}.
\end{align*}
The relative canonical coefficient upstairs is therefore $r-1$.
For a hyperplane containing $L$,
\[
\Phi^{*}\ell_{H}=tc_{H}(y),
\]
where $c_{H}(y)$ is a unit at the generic point of $E'_{L}$.
Hyperplanes not containing $L$ have order zero there. It follows from ($\ref{eqn:BB-fractional-sum}$) that 
the coherent pullback of the arrangement sheaf, relative to the automorphic frame, is $t^{-1}\mathscr{O}$ at that generic point. 
By Lemma $\ref{lem:BB-descent}$ and the choice of compatible rational sections in ($\ref{eqn:BB-Theta}$), 
this simple pole gives $\mathrm{coeff}_{E'_{L}}(\rho^{*}\Theta)=1$. Since $\rho$ has ramification order $e_{L}$ 
along $E'_{L}$, we obtain
\[
e_{L}.\mathrm{coeff}_{E_{L}}(\Theta)=\mathrm{coeff}_{E'_{L}}(\rho^{*}\Theta)=1.
\]
This proves the first formula.

For the second formula, let $q:W\to W/G\subset X$ be the local finite quotient chart used above. The full boundary 
($\ref{eqn:BB-boundary}$) gives
\[
K_{W}=q^{*}(K_{X}+\Delta).
\]
Lift $f$ to the arrangement resolution of $W$, and compare canonical divisors at $E'_{L}$. The relative canonical coefficient 
for the blowup is $r-1$, while the finite map between the resolutions contributes $e_{L}-1$ by ramification. Hence 
\[
r-1=e_{L}a(E_{L},X^{*},\Delta^{*})+(e_{L}-1).
\]
Solving this gives the second formula in ($\ref{eqn:BB-local-coefficients}$).

This calculation is entirely over $X$, so no cusp contribution occurs. Therefore, 
\[
a(E_{L},X^{*},\Delta^{*})>-1,
\]
by Theorem $\ref{thm:BB-log-canonicity}$.
\end{proof}

\begin{remark}\label{rem:BB-special-cases}
For a neat group, the two coefficients are $1$ and $r_{L}-1$. 
For a hyperplane stratum, $r_{L}=1$ and $e_{L}=m_{H}$, where $m_{H}$ is	its generic ramification order 
(set $m_{H}=1$ for an unbranched hyperplane). The formulas then read
\[
\mathrm{coeff}_{E_{H}}\Theta=\frac{1}{m_{H}},
\qquad
a(E_{H},X^{*},\Delta^{*})=-(1-\frac{1}{m_{H}}).
\]
The second coefficient recovers	exactly the boundary in ($\ref{eqn:BB-boundary}$).
\end{remark}

\section{Singularities for the GIT pair}\label{sec:GIT-non-lc}

In this section we discuss the MMP singularities for the corresponding pair on the GIT compactification, through the 
birational transformation from the log pair $(X^{*},\Delta^{*})$ on the Baily-Borel compactification, so that we can 
compare the logarithmic singularities on both sides.

According to Theorem $\ref{thm:GIT compactifications}$, we have that the arrangement complement $X^{\circ}$ can be 
extended to a compactification $\hat{X}^{\mathscr{H}}\cong Y^{ss}/\!\!/G$ which is of the GIT interpretation. 
If the relevant type IV arrangement $\mathscr{H}$ is understood, we write $\widehat{X^{\circ}}$ for $\hat{X}^{\mathscr{H}}$, 
$\tilde{X}$ for $\tilde{X}^{\mathscr{H}}$ and $X^{\Sigma}$ for $X^{\Sigma(\mathscr{H})}$ to suppress $\mathscr{H}$. 
By the discussion of Section $\ref{sec:birational-operation}$, we have the following diagram
\[
\begin{tikzpicture}[scale=2]
	\node (A) at (0,0) {$\widehat{X^{\circ}}$};
	\node (B) at (1,1) {$\tilde{X}$};
	\node (C) at (1.5,0.5) {$X^{\Sigma}$};
	\node (D) at (2,0) {$X^{*}$};
	\draw
	(A) edge[<-,>=angle 60]      (B)
	(B) edge[->,>=angle 60]      (C)
	(C) edge[->,>=angle 60]      (D)
	(A) edge[<->,>=angle 60,dashed]      (D);
\end{tikzpicture}
\]
for which $\tilde{X}\rightarrow X^{*}$ is an $\mathscr{H}$-arrangement resolution of $X^{*}$.

Let $n\geq3$, and consider the above common birational model 
\[
\widehat{X^{\circ}}\xleftarrow{\ g\ }\tilde{X}\xrightarrow{\ f\ }X^{*}
\]
associated with the arithmetic arrangement $\mathscr{H}$. Both morphisms are isomorphisms over $X^{\circ}$. 
The ample arrangement $\mathbb{Q}$-line bundle on $\widehat{X^{\circ}}$ is denoted by $\widehat{\mathscr{A}}$, 
with the weight-one normalization and the specified identification
\[
\widehat{\mathscr{A}}|_{X^{\circ}}\cong_{\mathbb{Q}}\mathscr{L}|_{X^{\circ}}
\]
from the preceding construction. Throughout this section we impose the additional hypothesis
\begin{equation}\label{eqn:GIT-boundary-codimension}
\mathrm{codim}_{\widehat{X^{\circ}}}\big(\widehat{X^{\circ}}\setminus X^{\circ}\big)\geq 2.
\end{equation}
When the hypotheses of the GIT compactification in the preceding section hold, the polarized period identification gives 
$\widehat{X^{\circ}}\cong Y^{ss}/\!\!/G$ and $X^{\circ}\cong U/G$ (see Section $\ref{sec:birational-operation}$). 
We first prove the discrepancy statements on the GIT compactification.

Write
\[
\Delta^{*}=\sum_{i}\left(1-\frac{1}{m_{i}}\right)D_{i}^{*}
\]
for the full orbifold boundary on $X^{*}$. Define its surviving branch component on the GIT side by the closure of 
$D_{i}\cap X^{\circ}$ in $\widehat{X^{\circ}}$ if $D_{i}$ meets $X^{\circ}$:
\begin{equation*}
\widehat{D}_{i}:=\overline{D_{i}\cap X^{\circ}}^{\widehat{X^{\circ}}},
\end{equation*}
and the corresponding surviving boundary on $\widehat{X^{\circ}}$ by 
\begin{equation}\label{eqn:GIT-boundary}
\widehat{\Delta}:=\sum_{D_{i}\cap X^{\circ}\neq\varnothing}
\left(1-\frac{1}{m_{i}}\right)\widehat{D}_{i}.
\end{equation}
Thus $\widehat{\Delta}$ is the closure of $\Delta|_{X^{\circ}}$ in $\widehat{X^{\circ}}$, with the same coefficients. 
It is effective, and all its coefficients are strictly less than one. Every branch component which meets $X^{\circ}$ 
is included, and a branch component removed by the arrangement contributes no divisor to ($\ref{eqn:GIT-boundary}$). 
By ($\ref{eqn:GIT-boundary-codimension}$), every prime divisor of $\widehat{X^{\circ}}$ meets $X^{\circ}$, 
so this extension is unique as a Weil divisor.

Choose compatible rational sections of a common divisible power of $\mathscr{L}$ and $\widehat{\mathscr{A}}$, 
and denote the resulting $\mathbb{Q}$-Cartier divisors by $P$ and $Q$, respectively. Thus 
$P|_{X^{\circ}}=Q|_{X^{\circ}}$. Recall the correction divisor
\begin{equation}\label{eqn:GIT-Theta}
\Theta=g^{*}Q-f^{*}P.
\end{equation}
Its support is contained in $\tilde{X}\setminus X^{\circ}$, under ($\ref{eqn:GIT-boundary-codimension}$), it is therefore 
$g$-exceptional. Choose canonical divisors on all birational models using the same rational top differential.

\begin{theorem}\label{thm:GIT-canonical-class}
The divisor $K_{\widehat{X^{\circ}}}+\widehat{\Delta}$ is $\mathbb{Q}$-Cartier and satisfies
\begin{equation}\label{eqn:GIT-canonical-class}
K_{\widehat{X^{\circ}}}+\widehat{\Delta}\sim_{\mathbb{Q}}n\widehat{\mathscr{A}}.
\end{equation}
\end{theorem}

\begin{proof}
The Baily-Borel canonical-class formula proved above gives an integer $N>0$ and a rational function 
$v\in\mathbb{C}(X)^{\times}$ such that
\begin{equation}\label{eqn:GIT-BB-rational}
K_{X^{*}}+\Delta^{*}=nP+\frac{1}{N}\mathrm{div}_{X^{*}}(v).
\end{equation}
Over $X^{\circ}$, the compatible canonical divisors, the definition	of $\widehat{\Delta}$, and $P|_{X^{\circ}}=Q|_{X^{\circ}}$ 
give
\[
\big(K_{\widehat{X^{\circ}}}+\widehat{\Delta}-nQ\big)|_{X^{\circ}}
=\frac{1}{N}\mathrm{div}_{X^{\circ}}(v).
\]
The function fields of $X^{\circ}$ and $\widehat{X^{\circ}}$ agree.	Hence
\[
K_{\widehat{X^{\circ}}}+\widehat{\Delta}-nQ-\frac{1}{N}\mathrm{div}_{\widehat{X^{\circ}}}(v)
\]
is a Weil $\mathbb{Q}$-divisor supported on	$\widehat{X^{\circ}}\setminus X^{\circ}$. Since there is no nonzero 
Weil divisor supported in this set by ($\ref{eqn:GIT-boundary-codimension}$), we obtain the exact equality 
\begin{equation}\label{eqn:GIT-target-rational}
K_{\widehat{X^{\circ}}}+\widehat{\Delta}=nQ+\frac{1}{N}\mathrm{div}_{\widehat{X^{\circ}}}(v).
\end{equation}
Since $Q$ is $\mathbb{Q}$-Cartier, the right hand side is $\mathbb{Q}$-Cartier. This proves both assertions.
\end{proof}

\begin{proposition}\label{prop:GIT-discrepancy-comparison}
With the compatible divisors above, one has
\begin{equation}\label{eqn:GIT-exact-comparison}
g^{*}\big(K_{\widehat{X^{\circ}}}+\widehat{\Delta}\big)=f^{*}(K_{X^{*}}+\Delta^{*})+n\Theta.
\end{equation}
Therefore, for every prime divisor $E$ on $\tilde{X}$,
\begin{equation}\label{eqn:GIT-discrepancy-comparison}
a\big(E,\widehat{X^{\circ}},\widehat{\Delta}\big)=a(E,X^{*},\Delta^{*})-n.\mathrm{coeff}_{E}\Theta.
\end{equation}
The same formula holds on a higher birational model after pulling back $\Theta$.
\end{proposition}

\begin{proof}
Both log canonical divisors are now known to be	$\mathbb{Q}$-Cartier. Pull back 
($\ref{eqn:GIT-BB-rational}$) and ($\ref{eqn:GIT-target-rational}$)	to $\tilde{X}$. The principal terms are both 
$N^{-1}\mathrm{div}_{\tilde{X}}(v)$ and cancel on subtraction. The remaining difference is $n(g^*Q-f^*P)=n\Theta$, 
proving	($\ref{eqn:GIT-exact-comparison}$).

Subtracting this equality from $K_{\tilde{X}}$ gives
\[
K_{\tilde{X}}-g^{*}\big(K_{\widehat{X^{\circ}}}+\widehat{\Delta}\big)=K_{\tilde{X}}-f^{*}(K_{X^{*}}+\Delta^{*})-n\Theta.
\]
Taking coefficients proves ($\ref{eqn:GIT-discrepancy-comparison}$). Pulling ($\ref{eqn:GIT-exact-comparison}$) back to 
any higher model gives the last assertion.
\end{proof}

Since $g_{*}\Theta=0$, pushing forward ($\ref{eqn:GIT-exact-comparison}$) also yields
\begin{equation}\label{eqn:GIT-pushforward}
K_{\widehat{X^{\circ}}}+\widehat{\Delta}=g_{*}f^{*}(K_{X^{*}}+\Delta^{*}).
\end{equation}

For a proper interior arrangement intersection $\mathbb{P}(L)\in\Lambda(\mathscr{H}_{|\mathbb{D}})$, recall the notation
$r_{L}=\mathrm{codim}_{V}L=\mathrm{codim}_{\mathbb{D}}\mathbb{D}_{L}$, and put
\[
C_{L}:=g(E_{L}).
\]
Here $E_{L}$ is the image of the upstairs divisor $E(L)$, and $e_{L}$ is its valuation ramification order on a uniformizing 
cover.

\begin{theorem}\label{thm:GIT-non-log-canonicity}
For every proper interior arrangement intersection $L$, one has
\begin{equation}\label{eqn:GIT-stratum-discrepancy}
a\big(E_{L},\widehat{X^{\circ}},\widehat{\Delta}\big)=-1-\frac{n-r_{L}}{e_{L}}.
\end{equation}
Its center satisfies
\begin{equation}\label{eqn:GIT-center-dimension}
\dim C_{L}=r_{L}-1,\qquad  \mathrm{codim}_{\widehat{X^{\circ}}}C_{L}=n-r_{L}+1.
\end{equation}
Under ($\ref{eqn:GIT-boundary-codimension}$), $r_{L}\leq n-1$. 
In particular, $C_{L}$ lies in the non-lc locus of $\big(\widehat{X^{\circ}},\widehat{\Delta}\big)$. 
If the relevant arrangement $\mathscr{H}$ is nonempty, this pair is not lc.
\end{theorem}

\begin{proof}
Substituting ($\ref{eqn:BB-local-coefficients}$) into ($\ref{eqn:GIT-discrepancy-comparison}$) gives
\begin{align*}
a\big(E_{L},\widehat{X^{\circ}},\widehat{\Delta}\big)
&=\left(\frac{r_{L}}{e_{L}}-1\right)-\frac{n}{e_{L}}\\
&=-1-\frac{n-r_{L}}{e_{L}}.
\end{align*}

To identify the center, consider the open part of $E(L)$ lying over $\mathbb{D}_{L}^{\circ}$ and away from the other 
arrangement	divisors. The arrangement construction identifies this open part with
\[
\mathbb{D}_{L}^{\circ}\times\mathbb{P}(V/L)^{\circ},
\]
and the contraction projects to the second factor (see Section $\ref{sec:birational-operation}$). The stabilizer of $L$ 
in $\Gamma$ acts on $V/L\cong L^{\perp}$ through a finite group: $L^{\perp}$ is rational negative definite, and after 
finite index passage this action preserves a full lattice. Its orthogonal lattice automorphism group is finite. 
Thus the quotient of the transversal factor has dimension $r_{L}-1$. Its closure is $C_{L}$, 
which proves ($\ref{eqn:GIT-center-dimension}$).

Since $C_{L}\subset\widehat{X^{\circ}}\setminus X^{\circ}$, condition ($\ref{eqn:GIT-boundary-codimension}$) gives 
$r_{L}-1\leq n-2$. Hence $r_{L}\leq n-1$ and
\[
a\big(E_{L},\widehat{X^{\circ}},\widehat{\Delta}\big)<-1.
\]
This proves that $C_{L}$ is contained in the non-lc locus. 
If the relevant arrangement $\mathscr{H}$ is nonempty, 
any hyperplane $H\in\mathscr{H}$ gives such a divisor, which completes the proof.
\end{proof}

In particular, for an arrangement hyperplane $H$ one has $r_{H}=1$ and $e_{H}=m_{H}$, where $m_{H}$ is its effective 
generic ramification order (equal to one when it is unbranched). Therefore,
\begin{equation}\label{eqn:GIT-hyperplane-discrepancy}
\displaystyle
a\big(E_{H},\widehat{X^{\circ}},\widehat{\Delta}\big)=-1-\frac{n-1}{m_{H}}<-1.
\end{equation}
The center $C_{H}$ is a point. Although $E_{H}$ is not exceptional for $f$, it is exceptional for $g$. 
Thus every contracted arrangement hyperplane contributes a non-lc point. 
The restriction to $X^{\circ}$ is klt by Theorem $\ref{thm:BB-log-canonicity}$, so the non-lc locus is contained 
in the complement. More generally,
\begin{equation}\label{eqn:GIT-nlc-locus}
\bigcup_{\mathbb{P}(L)\in\Lambda(\mathscr{H}_{|\mathbb{D}}),\ L\ne V}
C_{L}\subseteq\mathrm{Nlc}\big(\widehat{X^{\circ}},\widehat{\Delta}\big)
\subseteq\widehat{X^{\circ}}\setminus X^{\circ}.
\end{equation}
This inclusion records the centers given by interior arrangement divisors, additional centers may arise from valuations 
over the cusps.

So we have the following: 
\begin{corollary}\label{cor:non-lc to lc}
Assume that the polarized identification in the preceding GIT compactification identifies $Y^{ss}/\!\!/G$ with 
$\widehat{X^{\circ}}$. If the relevant arrangement $\mathscr{H}$ is nonempty and 
$\mathrm{codim}_{\widehat{X^{\circ}}}\big(\widehat{X^{\circ}}\setminus X^{\circ}\big)\geq 2$, 
then the birational transformation $\widehat{X^{\circ}}\dashrightarrow X^{*}$ 
turns a non-lc pair $(\widehat{X^{\circ}},\widehat{\Delta})$ to the lc pair $(X^{*},\Delta^{*})$.
\end{corollary}

\begin{proof}
The GIT assertion follows from Theorem $\ref{thm:GIT-non-log-canonicity}$ under the given identification. 
The Baily-Borel assertions were proved in the preceding section.
\end{proof}

\begin{remark}
The boundary $\widehat{\Delta}$ is specified by the	orbifold structure on the common open part. When the period 
identification is compatible with orbifold structures, it is the closure of the corresponding divisorial stabilizer boundary 
on $U/G$. The conclusion concerns this pair; a conclusion about the	underlying GIT variety with zero boundary requires 
a separate treatment unless $\widehat{\Delta}=0$.

Assumption ($\ref{eqn:GIT-boundary-codimension}$) is also essential	to the extension argument above. 
If the target has boundary divisors, equality on $X^{\circ}$ can leave an additional divisor supported on that boundary. 
In particular, a stratum with $r_{L}=n$	would produce a target boundary divisor and is excluded here. 
The discrepancy formula for the closure boundary cannot simply be carried over to that situation.
\end{remark}

\begin{remark}[Comparison with the ball formula \cite{Shen-2025}]
Put $k_{L}=n-r_{L}+1$, the codimension of $C_{L}$, and write $\lambda_{L}=-1/e_{L}$. Formula 
($\ref{eqn:GIT-stratum-discrepancy}$) becomes 
\[
a\big(E_{L},\widehat{X^{\circ}},\widehat{\Delta}\big)=(k_{L}-1)\lambda_{L}-1.
\]
For the corresponding ordinary arrangement valuation in a ball of dimension $n$, the canonical weight is $n+1$ and the same 
calculation gives $k_{L}\lambda_{L}-1$. The difference comes from the canonical automorphic weight. 
The type IV argument uses the ordinary arrangement blowup and its polarization correction.
\end{remark}

\section{Applications}\label{sec:applications}

We apply the preceding results to the moduli spaces of K3 surfaces of degrees $2$, $6$, and $8$, 
and to the moduli space of Enriques surfaces with a numerical polarization of degree $2$. 
As in the ball quotient examples, we specify the arithmetic group, the full orbifold boundary, 
and the arrangement involved in the birational modification. The last two divisors need not have the same support.

We note that there is a qualification in degrees $6$ and $8$: the application below is unconditional for the 
unigonal-hyperelliptic arrangement models. While their identifications with the customary complete intersection GIT
models does not follow from the preceding theorem. We explain the additional trielliptic locus and the precise limitation below. 
For degree $2$ and for the Shah-Sterk Enriques model, the corresponding GIT models are available.

\subsection{The K3 lattices and the full orbifold boundaries}\label{subsec:app-K3-lattices}

Let
\[
\Lambda_{\mathrm{K3}}=E_{8}(-1)\oplus E_{8}(-1)\oplus U\oplus U\oplus U,
\]
where $U$ is the hyperbolic plane. For $d\in\{1,3,4\}$ choose a primitive vector $h$ with $h^{2}=2d$, and put
\[
\Lambda_{2d}=h^{\perp}\cong E_{8}(-1)\oplus E_{8}(-1)\oplus U\oplus U\oplus\langle-2d\rangle,
\qquad
\Gamma_{2d}=\widetilde{O}^{+}(\Lambda_{2d}).
\]
The tilde $\widetilde{}$ denotes the kernel of the action on the discriminant group;
the superscript $+$ means preservation of a chosen component $\mathbb{D}_{2d}$ of the type IV domain. Set
\[
X_{2d}=\mathbb{D}_{2d}/\Gamma_{2d}, \qquad \dim X_{2d}=19.
\]
We use the full arithmetic quotient, allowing primitive nef and big polarizations and their polarized models 
with rational double points. 
For a primitive vector $v\in\Lambda_{2d}$, let $\mathrm{div}(v)$ be the positive generator of 
$(v,\Lambda_{2d})\subset\mathbb{Z}$.

The reflective-vector criterion and Eichler's criterion give the following complete list of branch components 
\cite[Section 7]{Gritsenko-Hulek-Sankaran}. Each row represents one orbit of hyperplanes, with vectors $v$ and $-v$ 
defining the same hyperplane.
\begin{center}
	\begin{tabular}{llll}
		\toprule
		Degree & Branch divisor & $v^{2}$ & $\mathrm{div}(v)$\\
		\midrule
		$2$ & $D_{2,n}$, nodal & $-2$ & $1$\\
		& $D_{2,u}$, unigonal & $-2$ & $2$\\
		\addlinespace
		$6,8$ & $D_{2d,n}$, nodal & $-2$ & $1$\\
		& $D_{2d,u}$, unigonal & $-2d$ & $2d$\\
		& $D_{2d,h}$, hyperelliptic & $-2d$ & $d$\\
		\bottomrule
	\end{tabular}
\end{center}
Indeed, a primitive negative vector defines a branch hyperplane precisely when its reflection or its negative belongs to
$\Gamma_{2d}$. The possibilities are $v^{2}=-2$, or $v^{2}=-2d$ with divisibility $d$ or $2d$. 
For $d=1$ these overlap and yield two orbits. For $d=3,4$ the $(-2)$-vectors have divisibility one and the
three rows are distinct. One checks the orbit counts in the cyclic discriminant group using Eichler's criterion. 
We note that all effective divisorial ramification orders in the examples above are two. so we have,
\begin{align}
\Delta_{2}^{*}&=\frac{1}{2}(D_{2,n}^{*}+D_{2,u}^{*}), \label{eqn:app-degree2-boundary} \\
\Delta_{2d}^{*}&=\frac{1}{2}(D_{2d,n}^{*}+D_{2d,u}^{*}+D_{2d,h}^{*}),
\quad d=3,4. \label{eqn:app-degree68-boundary}
\end{align}

The unigonal and hyperelliptic divisors have a geometric description in terms of isotropic classes $f$ in the K3 lattice. 
Their generic members satisfy respectively
\[
f^{2}=0,\quad h\cdot f=1, \qquad \text{and}\qquad f^{2}=0,\quad h\cdot f=2.
\]
For the second condition one excludes the unigonal component. 
Primitive normals are $h-2df$ and $h-df$, respectively, in the cases in which they occur in the table. 
This also explains the reflection property: the involution fixing $\langle h,f\rangle$ and negating its orthogonal complement 
extends to the K3 lattice and acts projectively as a reflection \cite[Section 8.1]{Looijenga-2003b}.

\subsection{K3 surfaces of degree two}\label{subsec:app-degree2}

Put
\[
Y_{2}=\mathbb{P}(H^{0}(\mathbb{P}^{2},\mathscr{O}_{\mathbb{P}^{2}}(6))),
\qquad G_{2}=\mathrm{SL}(3,\mathbb{C}),\qquad \mathcal{M}_{2}=Y_{2}/\!\!/G_{2}.
\]
A sextic curve with only simple singularities determines a K3 surface by resolving its double cover. 
The period map identifies the corresponding ADE locus with
\[
\mathscr{P}:\mathcal{M}_{2}^{ADE}\xrightarrow{\cong} X_{2}-D_{2,u}.
\]
In particular, the nodal divisor is preserved. A general point of $D_{2,n}$ represents a double plane branched along a 
one-nodal sextic; a general point of $D_{2,u}$ represents an elliptic K3 surface with a section and a degree-two 
semipolarization of the form $s+2f$.

Shah's GIT construction \cite{Shah} and the degree-two case of Looijenga's comparison \cite{Looijenga-2003b} 
extends the period map to an isomorphism
\[
\mathscr{P}:\mathcal{M}_{2}\xrightarrow{\cong}\hat{X}^{\mathscr{H}_{2,u}}(=:\widehat{X_{2}^{\circ}}).
\]
The unigonal mirrors are disjoint in $\mathbb{D}_{2}$. Their divisor is contracted to the point represented by a 
triple smooth conic. The complement of the ADE locus in this 
compactification has dimension two \cite{Looijenga-2003b}. Thus the 
codimension assumption in ($\ref{eqn:GIT-boundary-codimension}$) holds.

Let $\eta_{2}$ be the rational ample class descended from $\mathscr{O}_{Y_{2}}(1)$. The double-cover equation $w^{2}=F$ 
gives a holomorphic two-form homogeneous of degree $-1/2$ in $F$. Hence
\[
\eta_{2}|_{X_{2}^{\circ}}=2\mathscr{L}_{2}|_{X_{2}^{\circ}},
\qquad \widehat{\mathscr{A}}_{2}=\frac{1}{2}\eta_{2}.
\]
This is the central-involution condition in the proof of Theorem 8.6 in \cite{Looijenga-2003b}. 
If $D_{2,sing}$ is the sextic discriminant on $\mathcal{M}_{2}$, the surviving boundary is
\[
\widehat{\Delta}_{2}=\frac{1}{2}D_{2,sing}=\frac{1}{2}\widehat{D}_{2,n}.
\]
It is defined by the arithmetic orbifold structure, rather than by projective automorphisms of the sextic curve.

\begin{proposition}\label{prop:app-degree2}
The pair $(X_{2}^{*},\Delta_{2}^{*})$ is lc, whereas $(\mathcal{M}_{2},\frac{1}{2}\widehat{D}_{2,n})$ is 
non-lc at the triple-conic point. The discrepancy of the unigonal $E_{u}$ satisfies
\[
a(E_{u},\mathcal{M}_{2},\tfrac{1}{2}\widehat{D}_{2,n})=-10.
\]
Moreover,
\[
K_{\mathcal{M}_{2}}+\frac{1}{2}\widehat{D}_{2,n}\sim_{\mathbb{Q}}\frac{19}{2}\eta_{2}.
\]
\end{proposition}

\begin{proof}
The unigonal divisor is contracted to the GIT point representing a triple smooth conic (see also \cite{Laza-OGrady-2019}).
Since $n=19$ and $m_{H}=2$, formula ($\ref{eqn:GIT-hyperplane-discrepancy}$) gives $-1-18/2=-10$. 
The canonical relation follows from	($\ref{eqn:GIT-canonical-class}$) with $\widehat{\mathscr{A}}_{2}=\eta_{2}/2$. 
Log canonicity on the Baily-Borel side follows from Theorem $\ref{thm:BB-log-canonicity}$.
\end{proof}

\begin{remark}[Degree four case]
Degree four, corresponding to quartic K3 surfaces, has different arrangement geometry. 
In this case the hyperelliptic arrangement admits intersections of codimension 19 meeting the period domain. 
One can see the extreme case in the lattice calculation of \cite[Remark 8.2]{Looijenga-2003b}: 
a hyperbolic lattice of signature $(1, 19)$ embeds in the K3 lattice, with positive definite orthogonal complement of rank two. 
If $u, v$ are an orthogonal positive real basis of equal norm in that complement, then $z=u+\sqrt{-1}v$ satisfies
\[
(z,z)=0, \qquad (z,\bar{z})>0.
\]
It therefore gives a point of the type IV domain in the corresponding zero dimensional intersection stratum. 

In the elementary arrangement contraction, such a stratum has a transversal projective factor of dimension $18$. 
It would produce a boundary divisor in a $19$-dimensional target, precisely the situation excluded by 
($\ref{eqn:GIT-boundary-codimension}$). Thus neither Hartogs extension of the canonical relation nor 
the uncorrected identification with the GIT model follows from the argument of Section $\ref{sec:GIT-non-lc}$.

Laza-O’Grady explicitly discuss this obstruction and refine the comparison by a sequence of birational models 
\cite{Laza-OGrady-2018}. Their predicted quartic wall-crossing picture was subsequently established 
using K-stability by Ascher-DeVleming-Liu \cite{Ascher-DeVleming-Liu}. Those results do not identify every 
intermediate model with the single unweighted arrangement contraction used here. 
A discrepancy computation for the quartic GIT pair must track the actual polarization through these modifications.
\end{remark}

\subsection{K3 surfaces of degree six and eight}\label{subsec:app-degree6}

A general polarized K3 surface of degree $6$ is a complete intersection of a quadric and a cubic in $\mathbb{P}^{4}$. 
For the arithmetic application, take the unigonal-hyperelliptic arrangement and write
\[
X_{6}^{\circ}=X_{6}\setminus(D_{6,u}\cup D_{6,h}),
\qquad \mathcal{M}_{6}^{arr}=\widehat{X_{6}^{\circ}}.
\]
Here the superscript specifies the compactification determined by the arrangement.
Its surviving boundary is
\[
\widehat{\Delta}_{6}=\frac{1}{2}\widehat{D}_{6,n},
\qquad
\widehat{D}_{6,n}=\overline{D_{6,n}\cap X_{6}^{\circ}}^{\mathcal{M}_{6}^{arr}}.
\]
Looijenga's intersection calculation shows that unigonal mirrors meet no other contracted mirror in the domain, 
while distinct hyperelliptic mirrors may meet in codimension two. There are no interior arrangement intersections of 
larger codimension. The boundary of $\mathcal{M}_{6}^{arr}$ has dimension three by Corollary 8.5 of \cite{Looijenga-2003b}.

\begin{proposition}\label{prop:app-degree6}
The pair $(X_{6}^{*},\Delta_{6}^{*})$ is lc. The arrangement pair $(\mathcal{M}_{6}^{arr},\widehat{\Delta}_{6})$ 
is non-lc; both hyperplane types give
\[
a(E_{u},\mathcal{M}_{6}^{arr},\widehat{\Delta}_{6})
=a(E_{h},\mathcal{M}_{6}^{arr},\widehat{\Delta}_{6})=-10.
\]
At a codimension two hyperelliptic intersection, the ordinary arrangement valuation has $e_{L}=2$ and 
\[
a(E_{L},\mathcal{M}_{6}^{arr},\widehat{\Delta}_{6})=-\frac{19}{2}.
\]
Its center on $\mathcal{M}_{6}^{arr}$ is a curve. Furthermore,
$K_{\mathcal{M}_{6}^{arr}}+\widehat{\Delta}_{6}\sim_{\mathbb{Q}}19\widehat{\mathscr{A}}_{6}$.
\end{proposition}

\begin{proof}
The boundary dimension just recalled verifies the codimension hypothesis. The hyperplane assertions follow from
($\ref{eqn:GIT-hyperplane-discrepancy}$).
	
For the intersection assertion, choose isotropic classes $f_{1},f_{2}$ with $h\cdot f_{i}=2$ and $f_{1}\cdot f_{2}=1$, 
and put	$f_{3}=h-f_{1}-f_{2}$. These satisfy $f_{3}^{2}=0$, $h\cdot f_{3}=2$, 
and $f_{i}\cdot f_{j}=1$ for $i\ne j$. The three hyperelliptic normals
\[
v_{i}=h-3f_{i}
\]
have square $-6$ and sum zero. The same center lies on nodal mirrors with normals $f_{i}-f_{j}$, of square $-2$. 
In particular, $v_{1}$ and $f_{2}-f_{3}$ are orthogonal. Their two projective reflections 
belong to the arithmetic group; their product acts as $-1$ on the normal two-plane and trivially along the intersection. 
It therefore acts trivially on the exceptional projective line and by $-1$ on its normal coordinate. 
Thus $e_{L}=2$: a scalar orthogonal	transformation of the real normal space is necessarily $\pm1$. 
Substituting $n=19$, $r_{L}=2$, and $e_{L}=2$ in	($\ref{eqn:GIT-stratum-discrepancy}$) yields $-19/2$. 
The center has dimension $r_{L}-1=1$. The remaining assertions follow from the preceding canonical class theorems.
\end{proof}

A general polarized K3 surface of degree $8$ is the complete intersection of three quadrics in $\mathbb{P}^{5}$. 
Define
\[
X_{8}^{\circ}=X_{8}\setminus(D_{8,u}\cup D_{8,h}),
\qquad \mathcal{M}_{8}^{arr}=\widehat{X_{8}^{\circ}},
\qquad \widehat{\Delta}_{8}=\frac{1}{2}\widehat{D}_{8,n}.
\]
Unlike degree six, distinct mirrors in this contracted arrangement do not meet in $\mathbb{D}_{8}$. 
The boundary of $M_{8}^{arr}$ has dimension two by Corollary 8.5 of \cite{Looijenga-2003b}.

\begin{proposition}\label{prop:app-degree8}
The pair $(X_{8}^{*},\Delta_{8}^{*})$ is lc, whereas $(\mathcal{M}_{8}^{arr},\widehat{\Delta}_{8})$ is 
non-lc. More precisely,
\[
a(E_{u},\mathcal{M}_{8}^{arr},\widehat{\Delta}_{8})
=a(E_{h},\mathcal{M}_{8}^{arr},\widehat{\Delta}_{8})=-10,
\qquad
K_{\mathcal{M}_{8}^{arr}}+\widehat{\Delta}_{8}\sim_{\mathbb{Q}}19\widehat{\mathscr{A}}_8.
\]
\end{proposition}

\begin{proof}
Both contracted hyperplane orbits have generic ramification order two, and the stated boundary has codimension $17$. 
Apply ($\ref{eqn:GIT-hyperplane-discrepancy}$) and ($\ref{eqn:GIT-canonical-class}$) to get the desired formulas.
\end{proof}

We note that there is a difference between the arrangement compactification and the usual GIT compactification for the 
above degree $6$ and $8$ cases. The models in Propositions $\ref{prop:app-degree6}$ and $\ref{prop:app-degree8}$ 
should be distinguished from
\[
\mathcal{M}_{6}^{GIT}=\mathbb{P}H^{0}(Q,\mathscr{O}_{Q}(3))/\!\!/\mathrm{SO}_{5},
\qquad
\mathcal{M}_{8}^{GIT}=\mathrm{Gr}\big(3,H^0(\mathbb{P}^{5},\mathscr{O}(2))\big)
/\!\!/\mathrm{SL}_{6},
\]
where $Q\subset\mathbb{P}^{4}$ is a fixed smooth quadric and the second quotient uses the Pl\"ucker polarization. 
Their ADE period images omit, in addition, the primitive trielliptic divisor $D_{2d,t}$, characterized generically by
\[
f^{2}=0,\qquad h\cdot f=3,
\qquad \langle h,f\rangle\text{ primitive}.
\]
Li and Tian \cite{Li-Tian} prove that these GIT compactifications are not the Looijenga compactifications of their 
three divisor arrangement complements. They also show that the latter arrangement compactifications have 
divisorial boundary.

The trielliptic divisors are unramified at their generic points.
Indeed, primitive normals and their invariants are
\[
\begin{array}{c|c|c|c}
2d&v&v^{2}&\mathrm{div}(v)\\ \hline
6&h-2f&-6&2\\
8&3h-8f&-72&8
\end{array}
\]
and neither satisfies the reflective criterion. Thus these divisors have coefficient zero in the full orbifold boundary, 
despite their role in the complement of GIT period image.

This distinction has a direct geometric explanation. Fixing a smooth quadric in degree $6$ excludes the generic trielliptic 
model on a singular quadric. In degree $8$, a general trielliptic surface is a bidegree $(2,3)$ divisor in the Segre 
threefold $\mathbb{P}^{1}\times\mathbb{P}^{2}\subset\mathbb{P}^{5}$. 
It is not cut out by three quadrics: every quadric containing it contains the Segre threefold. 
The two divisor arrangement model preserves this locus. Additional birational transformations are 
therefore needed to reach the nets of quadrics GIT model.

\begin{remark}\label{rem:app-scope}
The preceding propositions prove non-log-canonicity of the specified arrangement pairs. 
They do not, by themselves, prove non-log-canonicity of the two discussed GIT pairs. Such a conclusion 
requires an additional pullback comparison or an independent discrepancy calculation. 
In particular, the three divisor arrangement cannot simply be substituted in the codimension two argument of 
the preceding section.
\end{remark}

\subsection{Enriques surfaces with a numerical polarization of degree two}
\label{subsec:app-Enriques}

The Enriques example concerns a specified numerical semipolarization (a nef and big numerical class), as in 
Shah and Sterk's constructions, rather than the unpolarized moduli space. Put $E_{10}=U\oplus E_{8}(-1)$ and write 
\[
\Lambda_{K3}=E_{10}\oplus E_{10}\oplus U, \qquad \iota(a,b,c)=(b,a,-c).
\]
The invariant and anti-invariant lattices are
\[
M=\Lambda_{K3}^{\iota}\cong E_{10}(2),
\qquad
N=\Lambda_{K3}^{-\iota}\cong U\oplus U(2)\oplus E_{8}(-2).
\]
Choose a standard basis $e,f$ of the $U$ in $E_{10}$ and set
\[
e^{+}=(e,e,0),\quad f^{+}=(f,f,0),\quad h^{+}=e^{+}+f^{+}.
\]
Thus $(h^{+})^{2}=4$, the degree of the polarization on the K3 cover of an Enriques surface with numerical polarization 
of square two. Let $\Gamma_{E}$ be the intersection of $\mathrm{O}^{+}(N)$ with the image, under restriction to $N$, 
of the isometries of $\Lambda_{K3}$ that commute with $\iota$ and fix $h^{+}$. For a chosen component $\mathbb{D}_{E}$, 
put $X_{E}=\mathbb{D}_{E}/\Gamma_{E}$. Its dimension is ten.

There are three divisorial branch components, denoted by $D_{-2}$, $D_{nod}$, and $D_{sp}$ below. 
The first comes from $(-2)$-vectors in $N$. The latter two come from even $(-4)$-vectors $\delta\in N$, 
where ``even'' means $\mathrm{div}(\delta)=2$, whose reflections belong to $\Gamma_{E}$. 
To distinguish them, use the discriminant identification
\[
A_{N}\cong E_{10}/2E_{10}=(E_{8}/2E_{8})\oplus(U/2U).
\]
For $D_{nod}$ the class of $\delta/2$ is a nonisotropic class in the $E_{8}$ summand, 
for $D_{sp}$ it is the class of $e+f$ in the $U$ summand. Therefore,
\begin{equation}\label{eqn:app-Enriques-boundary}
\Delta_{E}^{*}=\frac{1}{2}\big(D_{-2}^{*}+D_{nod}^{*}+D_{sp}^{*}\big).
\end{equation}

We show that this list exhausts all the divisorial branch components. The stable orthogonal group of $N$ is contained in 
$\Gamma_{E}$. The reflective classification for $N$ gives only $(-2)$-vectors and even $(-4)$-vectors, the former 
constitute one stable group orbit, while the stable group orbits of the latter are determined by their discriminant classes 
\cite{Gritsenko-Hulek}. The image of $\mathrm{O}(E_{10},e+f)$ in $\mathrm{O}(A_{N})$ is induced by 
$W(E_{8})\times\langle e\leftrightarrow f\rangle$. 
A $(-4)$-reflection induces the transvection $x\mapsto x+b(x,\alpha)\alpha$, where 
$\alpha=[\delta/2]$ and $q(\alpha)=1$. Such a transvection preserves the displayed two summands only if $\alpha$ lies 
entirely in one of them. The $E_{8}$ possibility gives one orbit, the $U$ possibility is the unique nonisotropic class $e+f$. 
Both transvections lift to the indicated stabilizer of the polarization. Here $q$ is the discriminant quadratic form and $b$ 
its polar form over $\mathbb{F}_{2}$. This gives exactly the two 
even-$(-4)$ orbits and proves ($\ref{eqn:app-Enriques-boundary}$).

On $Q=\mathbb{P}^{1}\times\mathbb{P}^{1}$, consider
\[
\sigma((x_{0}:x_{1}),(y_{0}:y_{1}))=((x_{0}:-x_{1}),(y_{0}:-y_{1})).
\]
The space of invariant $(4,4)$ equations has dimension thirteen.
Set
\[
Y_{E}=\mathbb{P}H^{0}(Q,\mathscr{O}_Q(4,4))^{\sigma}\cong\mathbb{P}^{12},\quad
G_{E}=C_{\mathrm{Aut}(Q)}(\sigma),\quad
\mathcal{M}_{E}=Y_{E}/\!\!/G_{E}.
\]
The connected component of $G_{E}$ is a two-dimensional torus. The double cover of $Q$ branched along an invariant ADE 
curve avoiding the four fixed points gives an Enriques surface after taking the quotient by the appropriate lift of $\sigma$. 
The special polarization is represented instead by a double cover of a quadric cone. The corresponding period divisor is 
$D_{sp}$ \cite{Looijenga-2003b}.

The special arrangement consists of the hyperplanes in $N\otimes\mathbb{C}$ perpendicular to $(-2)$-vectors $r$ of the 
K3 lattice with
\[
r\cdot e^{+}=1,\qquad r\cdot f^{+}=-1.
\]
It is one $\Gamma_{E}$-orbit and has maximum interior intersection codimension two.

Put $X_{E}^{\circ}=X_{E}-D_{\mathrm{sp}}$. By Looijenga’s projective period comparison \cite{Looijenga-2003b}, 
there is an isomorphism 
\[
\Phi:\mathcal{M}_{E}=Y_{E}/\!\!/G_{E}\xrightarrow{\ \sim\ }\widehat{X_{E}^{\circ}}.
\]
The arithmetic group in this comparison preserves $h^{+}$ and the chosen component $\mathbb{D}_{E}$, 
the special arrangement is the orbit of the hyperplanes defined by the roots $r$ with $r\cdot e^{+}=1$ and 
$r\cdot f^{+}=-1$. On the parameter side we use the full centralizer of $\sigma$, allowing interchange of the two rulings. 
The open parametrizing genuine nonspecial Enriques surfaces corresponds to $X_{E}-(D_{sp}\cup D_{-2})$. 
It is smaller than the arithmetic open $X_{E}^{\circ}$ used in the comparison of log pairs.

Let $W\subset\mathcal{M}_{E}$ be the stable quotient of the locus of branch curves that are smooth or have only ordinary nodes, 
allowing nodes at fixed points of $\sigma$. Then $\mathcal{M}_{E}-W$ has codimension at least two. Indeed, 
passage through any one of the four fixed points imposes one linear condition on the branch equation, 
the general member of each such hyperplane has a nondegenerate quadratic term there, hence an ordinary node. 
Away from the fixed points, the invariant system is the system of quadric sections of the four-nodal del Pezzo surface $Q/\sigma$. 
At a smooth point these sections prescribe arbitrary two-jets: singularity imposes three conditions, 
and degeneracy of the quadratic term imposes a fourth. Allowing the point to vary therefore leaves codimension 
at least two for the nonnodal locus. This codimension is preserved on the stable geometric quotient. 
Finally, the strictly polystable strata have dimension at most three, whereas $\dim\mathcal{M}_{E}=10$ \cite{Fortuna}.

For a branch curve in $W$, the double cover has at worst rational double points. After simultaneous resolution, 
its period lies in the interior $X_{E}$. Moreover, the pullbacks of the two rulings are nef, so its period lies 
outside $D_{sp}$: a root having intersections $1$ and $-1$ with these two classes cannot be of type $(1,1)$, 
since one of its two signs would then be effective. Thus $\Phi(W)\subset X_{E}^{\circ}$. 
In particular, $W$ is a common open large enough to determine divisors on $\mathcal{M}_{E}$. 
A general branch curve with a node at a fixed point gives a Coble degeneration and corresponds to the generic point of 
$D_{-2}$ \cite{Alexeev-Engel-Garza-Schaffler}. The relation $t=s^{2}$ describes the local reflection quotient there.

Let $\eta_{E}$ denote the rational GIT polarization induced by $\mathcal{O}_{Y_{E}}(1)$. The Enriques involution acts as 
$-I$ on $N$, hence it fixes the projective period and acts by $-1$ on the fiber of $\mathscr{L}_{E}$. 
This central sign contributes no branch divisor. To compare the line bundles, work locally on the parameter space with a 
square root $T$ of $\mathcal{O}_{Y_{E}}(1)$. The universal branch divisor has line bundle
\[
\mathcal{O}_{Q}(4,4)\boxtimes\mathcal{O}_{Y_{E}}(1).
\]
The corresponding double cover is therefore defined by $\mathcal{O}_{Q}(2,2)\boxtimes T$. 
Since $\omega_{Q}=\mathcal{O}_{Q}(-2,-2)$, the double-cover formula identifies its relative dualizing bundle with 
the pullback of $T$. This identification persists over the nodal fibers because the resolution of a rational double point 
is crepant. Squaring removes the choice of $T$, giving the identification of rational line bundles
\[
2\Phi^{*}\widehat{\mathscr{A}}_{E}=\eta_{E}\qquad\text{on }W.
\]
It extends to $\mathcal{M}_{E}$ by normality and the codimension bound. Thus coefficient degree $m$ corresponds to 
automorphic weight $2m$. The calculation includes the generic Coble fiber, so no undetermined multiple of the Coble divisor 
enters the polarization formula.

Under $\Phi$, let $\widehat{D}_{-2}$ and $\widehat{D}_{nod}$ denote the closures in $\mathcal{M}_{E}$ of 
$D_{-2}\cap X_{E}^{\circ}$ and $D_{nod}\cap X_{E}^{\circ}$, respectively. Restricting ($\ref{eqn:app-Enriques-boundary}$) 
to $X_{E}^{\circ}$ and taking closures gives
\begin{equation}\label{eqn:app-Enriques-GIT-boundary}
\widehat{\Delta}_{E}=\frac{1}{2}\widehat{D}_{-2}+\frac{1}{2}\widehat{D}_{nod},
\end{equation}
In particular, the Coble divisor occurs with coefficient $1/2$ because it is a surviving arithmetic reflection divisor. 
Its coefficient is not assigned merely because it parametrizes degenerations.

\begin{proposition}\label{prop:app-Enriques}
The Baily-Borel pair $(X_{E}^{*},\Delta_{E}^{*})$ is lc. The Shah-Sterk GIT pair 
$(\mathcal{M}_{E},\widehat{\Delta}_{E})$ is non-lc.
The valuation $E_{sp}$ of the special divisor satisfies
\[
a(E_{sp},\mathcal{M}_{E},\widehat{\Delta}_{E})=-\frac{11}{2}.
\]
Moreover,
\[
K_{X_{E}^{*}}+\Delta_{E}^{*}\sim_{\mathbb{Q}}10\mathscr{L}_{E},\qquad
K_{\mathcal{M}_{E}}+\widehat{\Delta}_{E}\sim_{\mathbb{Q}}10\widehat{\mathscr{A}}_{E}=5\eta_{E}.
\]
\end{proposition}

\begin{proof}
We verify the effective ramification along the contracted divisor directly. Take $r=(f-e,0,0)$, so that $r$ and $\iota(r)$ are 
orthogonal roots of the K3 lattice. Their reflection product $s_{r}s_{\iota(r)}$ commutes with $\iota$ and fixes $h^{+}$.
On $N$ it is the reflection in
\[
\delta=r-\iota(r),\qquad
\delta^{2}=-4,\qquad\mathrm{div}(\delta)=2.
\]
It fixes the corresponding special hyperplane pointwise and	negates its normal direction. Since the special mirrors form one 
orbit, their generic effective ramification order is two. 
Since $W\subset X_{E}^{\circ}$ and $\mathcal{M}_{E}-W$ has codimension at least two, Condition 
($\ref{eqn:GIT-boundary-codimension}$) holds. 
Then ($\ref{eqn:GIT-hyperplane-discrepancy}$), with $n=10$, gives $-1-9/2=-11/2$. The two canonical relations and log canonicity 
on the Baily-Borel side follow from	($\ref{eqn:BB-canonical-class}$) and ($\ref{eqn:GIT-canonical-class}$).
\end{proof}

We summarize the above discussions in the following corollary.

\begin{corollary}\label{cor:app-conclusion}
(I) For plane sextics and for the degree-two numerically polarized Enriques model, the birational map from the specified GIT model 
to the Baily-Borel compactification takes a non-lc pair to an lc pair. 

(II) The same conclusion holds for the unigonal-hyperelliptic arrangement models of degree-six and degree-eight K3 surfaces.
\end{corollary}

\begin{remark}
The conclusion concerns the pairs with the full surviving orbifold boundary, not necessarily the varieties with zero boundary.
\end{remark}

\bibliographystyle{alpha}
\bibliography{bibfile}

\begin{thebibliography}{AMRT75}

\bibitem[ADL23]{Ascher-DeVleming-Liu}
Kenneth Ascher, Kristin DeVleming, and Yuchen Liu.
\newblock K-stability and birational models of moduli of quartic {K}3 surfaces.
\newblock {\em Invent. Math.}, 232(2):471--552, 2023.

\bibitem[AEGS25]{Alexeev-Engel-Garza-Schaffler}
Valery Alexeev, Philip Engel, D.~Zack Garza, and Luca Schaffler.
\newblock Compact moduli of {E}nriques surfaces of degree 2.
\newblock {\em Nagoya Math. J.}, 259:581--624, 2025.

\bibitem[{Ale}96]{Alexeev}
Valery {Alexeev}.
\newblock {Log canonical singularities and complete moduli of stable pairs}.
\newblock 1996.
\newblock Preprint arXiv:alg-geom/9608013.

\bibitem[AMRT75]{Ash-Mumford-Rapoport-Tai}
A.~Ash, D.~Mumford, M.~Rapoport, and Y.~Tai.
\newblock {\em Smooth compactification of locally symmetric varieties}, volume
  Vol. IV of {\em Lie Groups: History, Frontiers and Applications}.
\newblock Math Sci Press, Brookline, MA, 1975.

\bibitem[BB66]{Baily-Borel}
W.~L. Baily, Jr. and A.~Borel.
\newblock Compactification of arithmetic quotients of bounded symmetric
  domains.
\newblock {\em Ann. of Math. (2)}, 84:442--528, 1966.

\bibitem[For23]{Fortuna}
Mauro Fortuna.
\newblock Cohomology of the moduli space of degree two {E}nriques surfaces.
\newblock {\em Ann. Sc. Norm. Super. Pisa Cl. Sci. (5)}, 24(2):839--878, 2023.

\bibitem[GH16]{Gritsenko-Hulek}
V.~Gritsenko and K.~Hulek.
\newblock Moduli of polarized {E}nriques surfaces.
\newblock In {\em K3 surfaces and their moduli}, volume 315 of {\em Progr.
  Math.}, pages 55--72. Birkh\"auser/Springer, [Cham], 2016.

\bibitem[GHS13]{Gritsenko-Hulek-Sankaran}
V.~Gritsenko, K.~Hulek, and G.~K. Sankaran.
\newblock Moduli of {K}3 surfaces and irreducible symplectic manifolds.
\newblock In {\em Handbook of moduli. {V}ol. {I}}, volume~24 of {\em Adv. Lect.
  Math. (ALM)}, pages 459--526. Int. Press, Somerville, MA, 2013.

\bibitem[LO18]{Laza-OGrady-2018}
Radu Laza and Kieran~G. O'Grady.
\newblock G{IT} versus {B}aily-{B}orel compactification for quartic {$K3$}
  surfaces.
\newblock In {\em Geometry of moduli}, volume~14 of {\em Abel Symp.}, pages
  217--283. Springer, Cham, 2018.

\bibitem[LO19]{Laza-OGrady-2019}
Radu Laza and Kieran O'Grady.
\newblock Birational geometry of the moduli space of quartic {$K3$} surfaces.
\newblock {\em Compos. Math.}, 155(9):1655--1710, 2019.

\bibitem[Loo03]{Looijenga-2003b}
Eduard Looijenga.
\newblock Compactifications defined by arrangements. {II}. {L}ocally symmetric
  varieties of type {IV}.
\newblock {\em Duke Math. J.}, 119(3):527--588, 2003.

\bibitem[Loo16]{Looijenga-2016}
Eduard Looijenga.
\newblock Moduli spaces and locally symmetric varieties.
\newblock In {\em Development of moduli theory---{K}yoto 2013}, volume~69 of
  {\em Adv. Stud. Pure Math.}, pages 33--75. Math. Soc. Japan, [Tokyo], 2016.

\bibitem[LT21]{Li-Tian}
Zhiyuan Li and Zhiyu Tian.
\newblock Moduli space of quasi-polarized {K}3 surfaces of degree 6 and 8.
\newblock {\em Chinese Ann. Math. Ser. B}, 42(3):427--450, 2021.

\bibitem[Mum77]{Mumford}
D.~Mumford.
\newblock Hirzebruch's proportionality theorem in the noncompact case.
\newblock {\em Invent. Math.}, 42:239--272, 1977.

\bibitem[Sha80]{Shah}
Jayant Shah.
\newblock A complete moduli space for {$K3$}\ surfaces of degree {$2$}.
\newblock {\em Ann. of Math. (2)}, 112(3):485--510, 1980.

\bibitem[{She}25]{Shen-2025}
Dali {Shen}.
\newblock {The MMP singularities of GIT versus Baily-Borel compactifications
  for the ball quotient case}.
\newblock 2025.
\newblock Preprint arXiv:2509.24412.

\end{thebibliography}
\end{document}